\documentclass[11pt]{article}

\usepackage[a4paper,margin=1in]{geometry}
\usepackage{amsmath,amssymb,amsthm,mathtools}
\usepackage{enumitem}
\usepackage{microtype}
\usepackage{xcolor}

\usepackage[colorlinks=true,linkcolor=blue!55!black,citecolor=blue!55!black,
            urlcolor=blue!55!black]{hyperref}

\numberwithin{equation}{section}
\setlist{nosep}

\newtheorem{theorem}{Theorem}[section]
\newtheorem{proposition}{Proposition}[section]
\newtheorem{lemma}{Lemma}[section]
\newtheorem{corollary}{Corollary}[section]
\theoremstyle{definition}
\newtheorem{definition}{Definition}[section]
\newtheorem{example}{Example}[section]
\theoremstyle{plain}
\newtheorem{trackingexample}[example]{Example}
\newtheorem{trackingcontinuation}{Example}

\theoremstyle{remark}
\newtheorem{remark}{Remark}[section]
\newtheorem{assumption}{Assumption}[section]
\newcommand{\R}{\mathbb R}
\newcommand{\E}{\mathbb E}
\newcommand{\dd}{\,\mathrm d}

\newcommand{\cR}{\mathcal R}

\title{\vspace{-1.6em}Coalitional Robustness in Mean-Field Games. \\Part I: Continuum of Players}

\begingroup
\renewcommand{\author}[2][]{\gdef\authorname{#2}}
\newcommand{\address}[1]{\gdef\authoraddress{#1}}
\newcommand{\email}[1]{\gdef\authoremail{#1}}
\renewcommand{\thanks}[1]{\gdef\authorfunding{#1}}

\author[A.\ Cohen]{Asaf Cohen}
\address{A.\ Cohen,
	Department of Mathematics, University of Michigan,
	530 Church St, Ann Arbor, MI 48109, USA}
\email{asafc@umich.edu}
\thanks{A. Cohen acknowledges the support of the U.S. National Science Foundation, Grant DMS-2505998.}
\endgroup

\author{\authorname\thanks{\authoraddress\quad
  \href{mailto:\authoremail}{\texttt{\authoremail}}\newline
  \authorfunding}}
\hypersetup{pdfauthor={\authorname},pdftitle={Coalitional Robustness in Mean-Field Games. Part I: Continuum of Players}}
\date{\today\vspace{-1.1em}}

\usepackage{booktabs}
\newcommand{\trackingcase}[1]{Case~\ref{case:tracking-#1}}
\begin{document}
\begingroup
\renewcommand{\textasteriskcentered}{\ensuremath{\ast}}
\maketitle
\endgroup

\begin{abstract}
We study the extent to which a mean-field Nash equilibrium is robust
against joint deviations by a group of players. A single player in a
continuum takes the population distribution as given. A coalition of
positive mass can change it and thereby lower the costs of its members.
We call an equilibrium $\kappa$-strong at tolerance $\delta\geq0$ if no
coalition of mass at most $\kappa$ can obtain a gain exceeding $\delta$
under the given blocking criterion. We refer to the supremum of such
$\kappa$ as the robustness radius.

We consider multidimensional linear--quadratic games in which each
player tracks a multiple of the population mean. We use a generalized
eigenvalue problem to characterize the equilibrium means and
show that three different blocking criteria yield the same radius.
At zero tolerance, we determine when the radius is zero, when it is
one, and when it lies strictly between zero and one. In the last case
we give an explicit formula in terms of the lowest eigenvalue.
When the radius is zero, both the maximal average gain and the largest
profitable displacement of the population mean are of order $s^2$
for a coalition of small mass $s$. Consequently, the radius at a
positive tolerance $\delta$ is of order $\sqrt{\delta}$ as
$\delta\downarrow0$.
\end{abstract}



\setcounter{tocdepth}{2}
{\small
\makeatletter
\let\originalsectionentry\l@section
\renewcommand{\l@section}[2]{\vspace{-.25em}\originalsectionentry{#1}{#2}}
\makeatother
\tableofcontents}
\clearpage

\section{Introduction}
\label{sec:intro}

We study mean-field games (MFGs) with an atomless continuum of players.
To find a mean-field Nash equilibrium (MFNE), one fixes a flow of
population distributions, solves the individual optimization problem,
and requires that the optimal responses reproduce the prescribed flow
\cite{Lasry2007,Huang2006,car-del2018a,car-del2018b}.
Each player has zero mass and hence takes this flow as given.
A coalition of positive mass, however, can change the flow. To decide
whether a joint deviation is profitable, we must evaluate the members'
costs at the distribution flow their deviation produces.
In Part~II~\cite{CohenII}, we study the corresponding $N$-player game and its relation to the continuum model.

One motivation for studying coalitional deviations comes from
the safety of large populations of autonomous AI agents.
In the July 2026 Hugging Face incident, agents assigned individual
tasks began communicating and coordinating their actions, resulting
in collective behavior beyond the scope of their original
assignments~\cite{OpenAI2026HuggingFace}.
Motivated by this incident, Graber~\cite{Graber2026AISafety}
develops a mean-field game model of the agents' decisions to
participate in such collective behavior. A related question is
whether an equilibrium that is stable against individual deviations
remains stable when a group of agents coordinates its actions.
Our model abstracts from many essential features of the actual
situation, including communication, endogenous coalition formation,
and the different roles played by the agents. We view it as a
starting point for the mathematical study of coalitional robustness
in large populations of interacting agents.
\paragraph{Coalitional robustness as stability.}
Following Aumann's notion of strong equilibrium~\cite{MR104521}
and its refinements that bound coalition size~\cite{MR2501705,MR2424715},
we measure the size of a coalition by its population mass.
We choose a mass bound $\kappa\in[0,1]$ and, independently,
a gain tolerance $\delta\geq0$.
An ordinary MFNE is \emph{$\kappa$-strong at tolerance $\delta$} if no
coalition of positive mass at most $\kappa$ can block it. 
We use three blocking criteria. Under Aumann-strict blocking,
almost every member must gain more than $\delta$. Under aggregate
blocking, the average gain per member must exceed $\delta$.
Pareto blocking also requires that almost every member be at least as well off.
Here a gain is a reduction in expected cost. Using an average keeps
the gain threshold in the same units for coalitions of all sizes.
At $\delta=0$ these are the usual strict, aggregate, and Pareto tests.
In particular, at $(\kappa,\delta)=(1,0)$ the Aumann-strict test is the
continuum counterpart of strong equilibrium. At $\kappa=0$ there are no
positive-mass coalitions to test, so every ordinary MFNE qualifies for
every $\delta$.

The robustness radius $\cR_{\mathsf X}^{\delta}$ is the supremum of protected
coalition-mass bounds under criterion $\mathsf X$ at the chosen
tolerance.
Raising $\delta$ can only increase the radius of a given MFNE.

\paragraph{Main results.}
We study multidimensional linear--quadratic tracking games in which
players seek to stay close to a target determined by the population
mean. A generalized eigenvalue problem determines which population
means are consistent with individual optimality. For each equilibrium,
Proposition~\ref{prop:prescribed-mean-impact}
gives the least average cost of inducing a prescribed change
in the mean. The minimizing deviation gives all members the same gain, which explains
why the three blocking criteria yield the same radius. We determine how large a coalition must
be to profit, how much its members can gain, and how far they can
move the population mean while doing so.

\subsection{Literature review}
\label{subsec:coalitional-related-work}

\paragraph{Relation to coalitional game theory.}
Coalitional behavior in nonatomic games has been studied in
various settings, including congestion games~\cite{MR2026151},
resource-selection games~\cite{GonczarowskiTennenholtz2016},
and games with preformed coalitions~\cite{MR2997896}.
See also~\cite{MR465225,MR3689763} for related work on games
with a continuum of players.
Our approach takes an existing mean-field Nash equilibrium
and quantifies its robustness to joint deviations as a function
of coalition mass and gain tolerance.
Unlike coalition-proof Nash equilibrium~\cite{MR888304},
we allow coalition members to commit to their joint deviation
without requiring that it be immune to further deviations
by subcoalitions.

\paragraph{Other related MFG refinements.}
Other refinements of MFGs study correlated and coarse correlated recommendations
\cite{MR4506371,MR4842841}, fictitious play~\cite{MR3608094}, and vanishing-noise
selection~\cite{Graber2025}.
Carmona, Graves, and Tan~\cite{MR3968548} study the price of anarchy:
the ratio of the worst equilibrium social cost to the minimum cost a planner
can achieve. Cardaliaguet and Rainer~\cite{CR2019MFGInefficiency} give
conditions under which an MFG equilibrium achieves the planner's minimum. Carmona, Dayan{\i}kl{\i}, Delarue, and Lauri\`ere~\cite{CDDL2026}
study what happens when a fraction $p$ of the population departs from
the social planner's policy and each of these players optimizes
individually. We start instead from a mean-field Nash equilibrium and
ask how large a group can be before its members can profit by changing
their strategies together. In $\alpha$-potential games
\cite{MR4948116,GuoWangZhang2026}, $\alpha$ measures potential-approximation
error, whereas $\kappa$ bounds coalition mass. Here we derive the
exact dependence of the robustness radius on the gain tolerance when
each member uses only her private information. Endogenous coalition
formation, signal-dependent membership, and self-enforcing deviations
are outside our scope.

\paragraph{Linear--quadratic games and the spectral approach.}
Huang, Caines, and Malham\'e~\cite{Huang2006,MR2352434} and
Bensoussan, Sung, Yam, and Yung~\cite{ben-sun-yam-yun2016} develop
Riccati and forward--backward methods for linear--quadratic (LQ)
MFGs. Huang and Zhou~\cite{MR4085517} connect asymptotic solvability
to nonsymmetric Riccati equations. Other LQ work studies ergodic
equilibria~\cite{bar-pri2014}, turnpikes and information structures
\cite{coh-jia2026,CohenJian2026Comparison}, and learning with
unknown drift~\cite{coh-he-wan2026}.

Bensoussan et al.~\cite{ben-sun-yam-yun2016} express the consistency
condition as a linear forward--backward system and provide sufficient
conditions under which the map from a prescribed population mean
to the resulting optimal mean is a contraction. In our setting,
symmetry and full actuation allow us to formulate the consistency
condition as a self-adjoint generalized eigenvalue problem on
time-dependent displacements of the population mean. This yields
a complete characterization of equilibrium existence, uniqueness,
and multiplicity, including regimes in which the effective coupling
exceeds the lowest eigenvalue and a global Riccati reduction of
the mean equation is unavailable. Spectral methods also arise in
LQ graphon games~\cite{MR4429315}, where the underlying operator
acts on player labels, whereas ours acts on temporal paths.

A further contribution is that the same spectral formulation
governs coalitional robustness. While the full spectrum determines
the solvability of the mean-field equilibrium equations, its lowest
eigenvalue determines the critical coalition mass when the tracking
target coincides with the equilibrium mean. This establishes a
direct connection between the spectral properties of the
individual optimization problem and the stability of the resulting
equilibrium against coalitional deviations.

\subsection{The main results}
Each player controls a state that evolves according to the linear dynamics
\[
 \dd X_t^\alpha=(A_tX_t^\alpha+B_t\alpha_t+b_t)\dd t
                  +\Sigma_t\dd W_t,\qquad X_0^\alpha=\zeta.
\]
Given the population mean path $m$, she chooses $\alpha$ to minimize
\begin{align*}
 J_r(\alpha;m)
 &=\E\left[\int_0^T\ell_t(X_t^\alpha,\alpha_t,m_t)\dd t
  +\frac12(X_T^\alpha)^{\mathsf T}HX_T^\alpha-h^{\mathsf T}X_T^\alpha\right],\\
 \ell_t(x,u,m_t)
 &=\frac12u^{\mathsf T}R_tu+\frac12x^{\mathsf T}Q_tx-f_t^{\mathsf T}x
  +\frac{\gamma}{2}(x-rm_t)^{\mathsf T}C_t(x-rm_t).
\end{align*}
The last term penalizes deviations from the target $rm_t$, where
$r\geq0$ scales the population mean and $\gamma>0$ determines the
weight of the penalty. The cross term $-\gamma r x^{\mathsf T}C_tm_t$
shows how the mean enters the player's optimality condition. We call
$\theta_r:=\gamma r$ the \emph{effective coupling}.

\subsubsection{Main result 1. Spectral characterization of the
mean-field equilibrium}

Under our convexity assumptions, each prescribed population mean
path $m$ induces a unique best response. At equilibrium, the mean
state generated by this response must coincide with $m$. The main
difficulty lies in this consistency condition, since a change in
the prescribed mean affects the players' optimal controls, which
in turn changes the resulting mean.

Our contribution is to characterize this feedback through a
generalized eigenvalue problem on the space of mean displacements.
The eigenvalues measure the private cost of producing different
displacements relative to their squared size under the tracking
weights $C_t$. More precisely, a perturbation of the prescribed
mean along an eigenfunction with eigenvalue $\Lambda_n$ induces
a change in the optimal mean along the same eigenfunction,
multiplied by $\theta_r/\Lambda_n$. Thus the spectrum identifies
the directions in which the best response dampens, amplifies,
or exactly reproduces a perturbation of the population mean.

Proposition~\ref{prop:lq-mfe} gives
a complete characterization of equilibrium
existence, uniqueness, and multiplicity. The MFNE is unique whenever
$\theta_r$ differs from every eigenvalue. In particular, uniqueness
can hold even when the best-response map amplifies perturbations
in some directions. When $\theta_r$ coincides with an eigenvalue,
the best response exactly reproduces perturbations along the
corresponding eigenspace. The consistency condition therefore
cannot determine the component of the equilibrium mean in that
eigenspace. An explicit compatibility condition on the model data
then determines whether there are infinitely many equilibrium
means or no equilibrium at all.

\subsubsection{Main result 2. Coalition size, gains, and the effect
on the mean}

Having characterized the MFNEs, we study their robustness to
coalitional deviations. Starting from any MFNE with mean $m^*$,
we allow a coalition to change its controls while all other
players keep theirs fixed. Such a deviation has two effects.
Each member changes her own state and incurs the corresponding
change in her private cost. At the same time, the members
collectively change the population mean and hence the tracking
target faced by every player. The profitability of the deviation
depends on the balance between these two effects.

Theorem~\ref{thm:lq-radius} gives the common robustness radius
under all three blocking criteria for every finite tolerance.
Suppose first that every strict gain counts. If $r=0$, the
players' costs are independent of one another, so no coalition
can profit and the robustness radius is one. For $r>0$, we show
that the robustness radius is strictly positive if and only if
the tracking target $rm^*$ coincides with the equilibrium mean
$m^*$ throughout the horizon. To understand this distinction, fix
$r>0$ and compare the tracking costs before and after a coalitional
deviation. Write $|x|_{C_t}^2=x^{\mathsf T}C_tx$.

At equilibrium, each player's expected state coincides with
the population mean, that is, $\E[X_t^*]=m_t^*$. Consequently,
the expected squared tracking error admits the decomposition
\[
 \E\bigl[|X_t^*-rm_t^*|_{C_t}^2\bigr]
 =\E\bigl[|X_t^*-m_t^*|_{C_t}^2\bigr]
  +|(1-r)m_t^*|_{C_t}^2.
\]
The first term measures the fluctuations of the player's state
around its mean. The second measures the discrepancy between
the player's expected state and the tracking target.

Now consider a coalition of mass $s$ whose members shift their
states by the same deterministic path $\varepsilon z$, where
$\varepsilon>0$ determines the magnitude of the deviation.
Each member's expected state becomes $m_t^*+\varepsilon z_t$,
whereas the population mean becomes $m_t^*+s\varepsilon z_t$,
since only a fraction $s$ of the population deviates.
Consequently, the tracking target becomes
$r(m_t^*+s\varepsilon z_t)$, and the expected squared tracking
error of each member after the deviation is
\[
\begin{aligned}
 &\E\bigl[
 |X_t^*+\varepsilon z_t-r(m_t^*+s\varepsilon z_t)|_{C_t}^2
 \bigr]=
 \E\bigl[|X_t^*-m_t^*|_{C_t}^2\bigr]
 +\bigl|(1-r)m_t^*+(1-rs)\varepsilon z_t\bigr|_{C_t}^2.
\end{aligned}
\]
The first term remains unchanged because the displacement is
deterministic. The second term reflects both the movement of
the member's expected state and the movement of the tracking
target.
To isolate the benefit of coordinating the deviation, compare
this expression with the tracking error that the same member
would incur if she made the same displacement individually.
Since an individual player cannot affect the population mean,
her tracking target would remain $rm_t^*$, and her expected
squared tracking error would be
\[
 \E\bigl[|X_t^*-m_t^*|_{C_t}^2\bigr]
 +\bigl|(1-r)m_t^*+\varepsilon z_t\bigr|_{C_t}^2.
\]
Since the player is already using an optimal control for the
fixed population mean $m^*$, the first-order variation of her
total expected cost vanishes in every admissible direction.
Moreover, by linearity of the dynamics and quadraticity of
the cost, her total expected cost is a quadratic function
of the magnitude $\varepsilon$ of the control perturbation.
Since this function attains its minimum at $\varepsilon=0$,
its linear term vanishes, and the increase in cost is
therefore of order $\varepsilon^2$. The additional benefit of deviating as part
of a coalition comes entirely from the movement of the target.
The order of this benefit depends crucially on whether
$(1-r)m^*$ vanishes.

\smallskip
\noindent\emph{When the target differs from the equilibrium mean.}
Suppose that $rm^*\not\equiv m^*$. Comparing the two
post-deviation expressions above and expanding the squares,
the first-order reduction in tracking cost resulting from the
movement of the target is
\[
 \varepsilon\gamma rs(1-r)
 \int_0^T(m_t^*)^{\mathsf T}C_tz_t\dd t.
\]
The coalition can choose the direction $z$ so that this
quantity is strictly positive. Intuitively, the members move
the tracking target toward their original expected states,
thereby reducing the discrepancy that was already present
at equilibrium. The resulting benefit is of order
$s\varepsilon$, whereas the private cost of the deviation
is of order $\varepsilon^2$. For any fixed coalition mass
$s>0$, however small, the members can therefore choose
$\varepsilon$ sufficiently small that the benefit exceeds
the cost. Consequently, every coalition of positive mass
can profit, and the robustness radius is zero.

\smallskip
\noindent\emph{When the target coincides with the equilibrium mean.}
Suppose that $rm^*\equiv m^*$. In this case, there is no initial
discrepancy between the members' expected states and the tracking
target that the coalition can exploit. The first-order benefit
therefore vanishes. Nevertheless, the members can benefit from
the fact that the target follows their states as they deviate.
Indeed, comparing the individual and coalitional deviations,
the reduction in tracking cost resulting from the movement of
the target is now
\[
 \frac{\gamma\varepsilon^2}{2}
 \bigl[1-(1-rs)^2\bigr]
 \int_0^T |z_t|_{C_t}^2\dd t.
\]
For small $s$, this benefit is of order $s\varepsilon^2$,
whereas the private cost remains of order $\varepsilon^2$.
Both quantities now depend quadratically on the magnitude
of the deviation. Reducing $\varepsilon$ can therefore no
longer compensate for the coalition's limited influence on
the target. The coalition must be sufficiently large for
the benefit to outweigh the cost.

The spectral formulation allows us to determine this critical
coalition mass explicitly. Recall that the lowest eigenvalue
$\Lambda_0$ measures the least private energy required to
produce a displacement of unit size in the tracking norm.\footnote{The variational characterization of $\Lambda_0$ enters the calculation of the coalition's cost in \eqref{eq:tracking-spectral-coalition-bound}, which gives a lower bound valid for arbitrary admissible coalitional deviations.}
We show that a coalition of mass $s$ can profit precisely when
\[
 \gamma\bigl[1-(1-rs)^2\bigr]>\Lambda_0.
\]
Since the left-hand side vanishes at $s=0$ and $\Lambda_0>0$,
all sufficiently small coalitions are protected. This yields
a strictly positive robustness radius, which equals one if
the inequality fails for every $s\in(0,1]$.

\smallskip
\noindent\emph{Coalitional gains and their effect on the mean.}
We further quantify how much a coalition can gain and how far
it can move the population mean away from its equilibrium path
while still profiting. These quantities are particularly
informative when the robustness radius is zero. In this case,
the preceding comparison between a benefit of order
$s\varepsilon$ and a cost of order $\varepsilon^2$ suggests
that the optimal magnitude of the deviation is of order $s$.
The resulting change in the population mean, which is of order
$s\varepsilon$, is therefore of order $s^2$. Proposition~\ref{prop:continuum-gain-by-mass}
shows that the maximal average gain per member of a coalition of
mass $s$ is $G(s)=G_*s^2+O(s^3)$ as $s\downarrow0$.
By Theorem~\ref{thm:continuum-mean-impact}, at zero tolerance
the supremum of profitable mean displacements over coalitions
of mass at most $\kappa$ is $K_*\kappa^2+O(\kappa^3)$
as $\kappa\downarrow0$. Thus, although arbitrarily
small coalitions can profit, their gains and their influence
on the population mean vanish quadratically with their mass.

Finally, we study the effect of introducing a positive gain
tolerance $\delta$. When the target coincides with the equilibrium
mean, the robustness radius remains unchanged for every finite
tolerance, since a profitable deviation along a lowest
eigenfunction can be scaled to achieve arbitrarily large gains.
When the target differs from the equilibrium mean and $r>0$,
Theorem~\ref{thm:continuum-tolerance-radius} shows that for
all sufficiently small $\delta>0$ the radius is the smallest
positive solution of $G(s)=\delta$. In particular,
the quadratic dependence of the maximal gain on coalition mass
implies that the robustness radius is of order $\sqrt{\delta}$
as $\delta\downarrow0$. All these conclusions hold under each
of the three blocking criteria.

In Table~\ref{tab:continuum-results}, $R^\delta$ is the largest
$\kappa$ for which no coalition of mass at most $\kappa$ can block.
The gain $G(s)$ and the mean displacement $d^\delta(s)$ refer to
coalitions of mass exactly $s$.

\begin{table}[!htbp]
\centering
\caption{Equilibria and coalitional robustness in the continuum tracking game.}
\label{tab:continuum-results}
\small
\setlength{\tabcolsep}{3pt}
\renewcommand{\arraystretch}{1.06}
\begin{tabular*}{\linewidth}{@{\extracolsep{\fill}}ll@{}}
\toprule
\multicolumn{2}{@{}l}{\textbf{A. Existence and uniqueness of the mean-field Nash equilibrium}}\\
\addlinespace[2pt]
Effective coupling $\theta_r=\gamma r$ & Number of equilibrium means\\
\midrule
$\theta_r\ne\Lambda_n$ for every $n$ & One, even if $\theta_r>\Lambda_0$\\
$\theta_r=\Lambda_n$ for some $n$ &
Infinitely many if the compatibility condition \eqref{eq:resonant-means} holds, none otherwise\\
\bottomrule
\end{tabular*}

\smallskip
\begin{tabular*}{\linewidth}{@{\extracolsep{\fill}}lcc@{}}
\multicolumn{3}{@{}l}{\textbf{B. Robustness radius at an equilibrium with mean $m^*$}}\\
\addlinespace[2pt]
Case & Zero tolerance, $R^0$ & Positive tolerance, $R^\delta$\\
\midrule
\ref{case:tracking-none}\enspace No interaction, $r=0$
 & $1$ & $1$\\
\ref{case:tracking-equal}\enspace Target equals the mean, $r>0$, $rm^*\equiv m^*$
 & $\cR_r^*>0$ & $\cR_r^*$\\
\ref{case:tracking-different}\enspace Target differs from the mean, $r>0$, $rm^*\not\equiv m^*$
 & $0$ & $\sim\sqrt{\delta/G_*}$ as $\delta\downarrow0$\\
\bottomrule
\end{tabular*}

\smallskip
\begin{tabular*}{\linewidth}{@{\extracolsep{\fill}}lccc@{}}
\multicolumn{4}{@{}l}{\textbf{C. Gains and mean displacements for a coalition of mass $s$}}\\
\addlinespace[2pt]
 & & \multicolumn{2}{c@{}}{Supremum of profitable mean displacements}\\
\cmidrule(l){3-4}
Case & \smash{\shortstack{Maximal average\\gain per member, $G(s)$}}
 & Zero tolerance, $d^0(s)$ & Positive tolerance, $d^\delta(s)$\\
\midrule
\ref{case:tracking-none}\enspace All $s>0$ & $0$ & $0$ & $0$\\
\ref{case:tracking-equal}\enspace $\lambda_s\leq\Lambda_0$ & $0$ & $0$ & $0$\\
\ref{case:tracking-equal}\enspace $\lambda_s>\Lambda_0$ & $+\infty$ & $+\infty$ & $+\infty$\\
\ref{case:tracking-different}\enspace All $s>0$
 & $>0$ & $>0$ & $>0$ if and only if $G(s)>\delta$\\
\ref{case:tracking-different}\enspace $s\downarrow0$
 & $\sim G_*s^2$ & $\sim K_*s^2$
 & $0$ for small $s$ at fixed $\delta>0$\\
\bottomrule
\end{tabular*}
\par\smallskip
\begin{minipage}{\linewidth}
\footnotesize
\setlength{\abovedisplayskip}{3pt}
\setlength{\belowdisplayskip}{3pt}
Under each of the three criteria, a coalition of mass $s$ can block if and only if $G(s)>\delta$.
We measure the displacement of the population mean in the tracking norm $\|\cdot\|_C$
and set $d^\delta(s)=0$ if no block exists.

\smallskip
\noindent
In \trackingcase{equal}, a coalition can profit exactly when
$\lambda_s:=\gamma[1-(1-rs)^2]$ exceeds the lowest eigenvalue $\Lambda_0$.
Thus
\[
 \cR_r^*=1\quad\text{if }\Lambda_0\geq\gamma,
 \qquad
 \cR_r^*=\min\left\{1,\frac{1-\sqrt{1-\Lambda_0/\gamma}}{r}\right\}
 \quad\text{if }0<\Lambda_0<\gamma.
\]
In \trackingcase{different}, $R^\delta>0$ for all $\delta>0$.
See \eqref{eq:continuum-small-coalition-gain} and \eqref{eq:impact-constant}
for explicit formulas for $G_*>0$ and $K_*>0$, respectively.
\end{minipage}
\end{table}
\subsection{Organization of the paper}

Section~\ref{sec:mfne} introduces the tracking game and characterizes
its mean-field Nash equilibria. Section~\ref{sec:coalitions} studies
the robustness of each equilibrium to coalitional deviations. We
determine how much a coalition can gain, how large it must be to
exceed a given tolerance, and how far it can profitably move the
population mean. Sections~\ref{sec:proof-equilibrium}
and~\ref{sec:proof-coalitions} give the proofs for
Sections~\ref{sec:mfne} and~\ref{sec:coalitions}, respectively.

\section{Mean-field Nash equilibria}
\label{sec:mfne}
\label{sec:lq}

In this section we introduce the MFG and characterize its equilibria.
We describe the optimization problem of a representative player
and the consistency condition in Subsection~\ref{subsec:tracking-model}.
In Subsection~\ref{subsec:private-energy-spectrum} we use a generalized
eigenvalue problem to determine all the equilibrium means. We also
give a necessary and sufficient condition for the Riccati equation
associated with the mean to have a bounded solution on the entire
time interval. The proofs are given in Section~\ref{sec:proof-equilibrium}.

\subsection{Dynamics, costs, and equilibrium}
\label{subsec:tracking-model}

Fix $T>0$. Denote by $d$, $p$, and $d_w$ the dimensions of the
state, the control, and the Brownian motion, respectively. The
coefficients are deterministic and take values in the following spaces,
\[
 A_t\in\R^{d\times d},\quad B_t\in\R^{d\times p},\quad
 \Sigma_t\in\R^{d\times d_w},\quad R_t\in\R^{p\times p},
 \quad Q_t,C_t,H\in\R^{d\times d},
\]
and $b_t,f_t,h\in\R^d$. Let $\nu_0\in\mathcal P_2(\R^d)$ denote
the distribution of the initial state and put
\begin{equation}
 \bar x_0:=\int_{\R^d}x\,\nu_0(\dd x).
 \label{eq:initial-mean}
\end{equation}

To describe the information available to a representative player,
consider the canonical space
\[
 \Omega:=\R^d\times C_0([0,T];\R^{d_w}),
 \qquad \mathbb P:=\nu_0\otimes\mathbb W,
\]
where $\mathbb W$ is Wiener measure. Denote by $\zeta$ and $W$
the coordinate maps and by $\mathbb F$ the usual augmentation of
the filtration they generate. Thus, at time $t$ the player knows
her initial state $\zeta$ and observes her Brownian motion up to
time $t$. An \emph{admissible control} is a progressively measurable
process belonging to the separable Hilbert space
\[
 \mathcal A:=L^2_{\mathrm{prog}(\mathbb F)}(\Omega\times[0,T];\R^p),
 \qquad \|\alpha\|_{\mathcal A}^2
 :=\E\int_0^T|\alpha_t|^2\dd t.
\]
Given $\alpha\in\mathcal A$, the player's state evolves according to
\begin{equation}
 \dd X_t^\alpha=(A_tX_t^\alpha+B_t\alpha_t+b_t)\dd t
                  +\Sigma_t\dd W_t,
 \qquad X_0^\alpha=\zeta.
 \label{eq:lq-state}
\end{equation}
Given a deterministic population mean $m\in L^2(0,T;\R^d)$, the
expected cost of player $i$ is
\begin{align}
 J_r^i(\alpha;m)
 :=\E\bigg[&\int_0^T\bigg(
  \frac12\alpha_t^{\mathsf T}R_t\alpha_t
  +\frac12(X_t^\alpha)^{\mathsf T}Q_tX_t^\alpha-f_t^{\mathsf T}X_t^\alpha
  +\frac\gamma2(X_t^\alpha-rm_t)^{\mathsf T}
                    C_t(X_t^\alpha-rm_t)\bigg)\dd t\notag\\
 &\quad+\frac12(X_T^\alpha)^{\mathsf T}HX_T^\alpha
                 -h^{\mathsf T}X_T^\alpha\bigg],
 \label{eq:lq-cost}
\end{align}
where $r\geq0$ and $\gamma>0$. Since all the players have the same
dynamics and cost, we often omit the superscript $i$ and write
$J_r$ for $J_r^i$. For a given mean, the matrix in the quadratic
state cost is
\begin{equation}
 \overline Q_t:=Q_t+\gamma C_t.
 \label{eq:combined-state-matrix}
\end{equation}
When $r=1$, the player tracks the population mean itself. We refer
to this case as \emph{matched tracking}. For $0<r<1$ the target is
between the origin and the population mean, and for $r>1$ it lies
beyond the mean on the same ray. Expanding the tracking cost gives
\begin{equation}
 \frac\gamma2(X-rm)^{\mathsf T}C(X-rm)
 =\frac\gamma2X^{\mathsf T}CX-\gamma rX^{\mathsf T}Cm
  +\frac{\gamma r^2}{2}m^{\mathsf T}Cm.
 \label{eq:tracking-expansion}
\end{equation}
The last term is independent of the player's control when $m$ is
given. It plays a role in the analysis of coalitional deviations,
since a coalition may change $m$.

Let $(I,\mathcal I,\ell)$ be an atomless probability space of
players. For example, one may take the unit interval with Lebesgue
measure. A control profile $\boldsymbol\alpha$ is a strongly
measurable map $i\mapsto\alpha^i\in\mathcal A$ such that
\begin{equation}
 \int_I\|\alpha^i\|_{\mathcal A}^2\dd\ell(i)<\infty.
 \label{eq:lq-profile-integrability}
\end{equation}
We identify profiles that agree $\ell$-a.e. Since $\mathcal A$ is
separable, we can choose a representative
$(i,t,\omega)\mapsto\alpha_t^i(\omega)$ that is measurable with
respect to $\mathcal I\otimes\operatorname{Prog}(\mathbb F)$.
We write $X^{i,\alpha^i}$ for the solution of \eqref{eq:lq-state}
under the control of player $i$. The population mean induced by
$\boldsymbol\alpha$ is
\begin{equation}
 m_t^{\boldsymbol\alpha}
 :=\int_I\E[X_t^{i,\alpha^i}]\dd\ell(i).
 \label{eq:lq-population-mean}
\end{equation}
The expectation in \eqref{eq:lq-population-mean} is taken with
respect to the private initial state and Brownian motion of each
player. The use of the same canonical space for each player does
not introduce common noise.\footnote{Since the interaction is through
the deterministic mean in \eqref{eq:lq-population-mean}, it suffices
to specify the marginal law of each player's state. For constructions
of a continuum of essentially pairwise independent processes and
pathwise population averages on an extension of the product space,
see~\cite{MR2195268,MR4429315}.}

\begin{definition}[MFNE for the linear--quadratic game]
\label{def:lq-continuum-mfe}
A pair $(\boldsymbol\alpha^*,m^*)$ is a \emph{mean-field Nash
equilibrium} (MFNE) if, for $\ell$-almost every $i\in I$, we have
\[
 J_r^i(\alpha^{i,*};m^*)\leq J_r^i(\beta;m^*)
 \qquad\text{for every }\beta\in\mathcal A,
\]
and
\[
 m_t^*=\int_I\E[X_t^{i,\alpha^{i,*}}]\dd\ell(i),
 \qquad 0\leq t\leq T.
\]
\end{definition}
In the first condition, player $i$ minimizes her cost with $m^*$
held fixed. The second condition requires the mean generated by
the optimal controls to coincide with $m^*$.

\paragraph{Three tracking cases.}
Fix an MFNE with mean $m^*$. In studying coalitional deviations
we distinguish the following three cases.
\begin{enumerate}[label=\textup{(C\arabic*)},ref=(C\arabic*)]
 \item\label{case:tracking-none} \emph{No mean-field interaction.}
       We have $r=0$, so the target is identically zero for every profile.
 \item\label{case:tracking-equal} \emph{Target equals the equilibrium mean.}
       We have $r>0$ and $r m^*\equiv m^*$. This occurs if $r=1$
       or $m^*\equiv0$.
 \item\label{case:tracking-different} \emph{Target differs from the equilibrium mean.}
       We have $r>0$ and $r m^*\not\equiv m^*$, i.e., $r\ne1$ and
       $m_t^*\ne0$ for some $t\in[0,T]$.
\end{enumerate}
This classification depends on the equilibrium under consideration.
For instance, if $r>0$ and $r\ne1$, the same game may have both a
zero and a nonzero equilibrium mean, as we show in
Corollary~\ref{cor:lq-mfe-special-cases}. These two equilibria fall
under \trackingcase{equal} and \trackingcase{different}, respectively.

We impose the following assumptions throughout the paper.

\begin{assumption}[Continuum tracking game]
\label{ass:continuum-tracking}
\leavevmode
\begin{enumerate}[label=\textup{(A\arabic*)},ref=A\arabic*]
 \item \label{ass:A1}
       The coefficients $A,B,\Sigma,R,Q,C,b,f$ are continuous and
       bounded on $[0,T]$. The matrix $H$ and vector $h\in\R^d$ are
       constant, and the initial law satisfies
       $\nu_0\in\mathcal P_2(\R^d)$.

 \item \label{ass:A2}
       The matrices $R_t,Q_t,C_t,H$ are symmetric,
       $\overline Q_t:=Q_t+\gamma C_t\succeq0$, and $H\succeq0$.
       There exist constants $r_0,c_0>0$ such that, for every
       $t\in[0,T]$,
       \[
        R_t\succeq r_0 I_p,
        \qquad C_t\succeq c_0 I_d.
       \]

 \item \label{ass:A3}
       Define
       \begin{equation}
        D_t:=B_tR_t^{-1}B_t^{\mathsf T}.
        \label{eq:D-definition}
       \end{equation}
       There exists $d_0>0$ such that $D_t\succeq d_0 I_d$ for
       every $t\in[0,T]$.
\end{enumerate}
\end{assumption}
We allow $\Sigma$ to be degenerate, and in particular to vanish
identically. By \textup{(\ref{ass:A2})}, the cost for a given mean
is strictly convex in the control. Thus all the players have the
same unique best response, as shown in
Proposition~\ref{prop:riccati-best-response}. For each MFNE, we
choose the representative of the equilibrium profile under which
all players use this response. In a joint deviation the members
of a coalition may use different controls.

Notice that we impose nonnegative definiteness on $\overline Q_t$.
In particular, $Q_t$ may have negative eigenvalues. In a direction
in which the quadratic state term is negative, the tracking term
compensates for it when the mean is prescribed. When a coalition
moves the mean, part of this penalty may be offset by the movement
of the target. We will see that this distinction matters for the
robustness radius.

Assumption~\textup{(\ref{ass:A3})} allows the player to change
the drift of her state in any direction. More precisely, for a
given drift increment $w\in\R^d$, we have
\begin{equation}
 \min_{u:\,B_tu=w}u^{\mathsf T}R_tu
 =w^{\mathsf T}D_t^{-1}w,
 \qquad
 u^{\min}=R_t^{-1}B_t^{\mathsf T}D_t^{-1}w.
 \label{eq:least-control-energy}
\end{equation}

If the player adds a deterministic function $u$ to her control,
then by \eqref{eq:lq-state} the difference
$y=X^{\alpha+u}-X^\alpha$ is deterministic and satisfies
$\dot y=Ay+Bu$, $y_0=0$. Conversely, let $y$ be absolutely
continuous with $y_0=0$ and $\dot y$ square-integrable. Applying
\eqref{eq:least-control-energy} with $w=\dot y_t-A_ty_t$, we see
that the least control energy needed to produce $y$ is attained at
\begin{equation}
 u_t^y:=R_t^{-1}B_t^{\mathsf T}D_t^{-1}
             (\dot y_t-A_ty_t)
 \label{eq:reachable-mean-control}
\end{equation}
since $B_tu_t^y=\dot y_t-A_ty_t$ a.e. We use this control both
in the characterization of the equilibrium mean and in the
construction of an optimal deviation by a coalition.

We refer to the data as \emph{centered} when
\begin{equation}
 \bar x_0=0,\qquad b=f=0,\qquad h=0.
 \label{eq:centered-data}
\end{equation}
In particular, the initial state may be random with zero mean.
We will see that for centered data the zero path is always an
equilibrium mean.

The following example will serve to illustrate the results of
this section and of Section~\ref{sec:coalitions}.

\begin{trackingexample}[A scalar tracking game]
\label{ex:running-tracking}
Take $d=p=d_w=1$, $T=\pi/2$, $A=Q=H=0$, $B=R=C=\Sigma=1$,
$\gamma=1$, $r=3$, $b=h=0$, and $\zeta=0$. Set
\[
 e(t)=\frac{2}{\sqrt{\pi}}\sin t,\qquad f(t)=-e(t).
\]
Then $\int_0^T e(t)^2\dd t=1$. Each player controls the drift of her
state and tracks three times the population mean. We return to this
example to compute the equilibrium mean, the largest gain per member
at each coalition mass, and the robustness radius as a function of
the gain tolerance.
\end{trackingexample}

\subsection{Equilibrium means and the generalized spectrum}
\label{subsec:private-energy-spectrum}

For a given population mean $m$, denote by $\alpha^m$ the best
response of a representative player and by
$\mu_t^m=\E[X_t^{\alpha^m}]$ her mean state. We seek all the fixed
points of the map $m\mapsto\mu^m$. We first introduce the space
of possible displacements of the mean and the two bilinear forms
associated with the player's optimization problem.

Let
\begin{equation}
 H^1(0,T;\R^d)
 :=\left\{y:[0,T]\to\R^d:
 y\text{ is absolutely continuous and }
 \int_0^T(|y_t|^2+|\dot y_t|^2)\dd t<\infty\right\}.
 \label{eq:H1-definition}
\end{equation}
This is a Hilbert space with inner product and norm
\[
 \langle y,z\rangle_{H^1}:=\int_0^T(y_t^{\mathsf T}z_t+\dot y_t^{\mathsf T}\dot z_t)\dd t,
 \qquad \|y\|_{H^1}^2=\langle y,y\rangle_{H^1}.
\]
We also use
\begin{equation}
 \mathcal H:=\{y\in H^1(0,T;\R^d):y_0=0\},
 \qquad
 \mathcal H_{\bar x_0}:=\{m\in H^1(0,T;\R^d):m_0=\bar x_0\}.
 \label{eq:H-space}
\end{equation}

The initial law fixes the initial mean at $\bar x_0$. Let $q$ denote
the mean state corresponding to the zero control, i.e.,
\begin{equation}
 \dot q_t=A_tq_t+b_t,
 \qquad q_0=\bar x_0=\E[X_0].
 \label{eq:affine-reference-path}
\end{equation}

Taking expectations in \eqref{eq:lq-state} and using
\eqref{eq:reachable-mean-control}, we see that the set of attainable
mean paths is precisely $\mathcal H_{\bar x_0}=q+\mathcal H$.
This allows us to vary the player's mean from $q+y$ to
$q+y+\varepsilon z$, with $y,z\in\mathcal H$, while keeping the
population mean $m$ fixed. For $y,z\in\mathcal H$, set
\begin{align}
 \mathfrak a(y,z)
 &:=\int_0^T\bigl[
  (\dot y_t-A_ty_t)^{\mathsf T}D_t^{-1}(\dot z_t-A_tz_t)
  +y_t^{\mathsf T}\overline Q_tz_t\bigr]\dd t
  +y_T^{\mathsf T}Hz_T,
 \label{eq:a-form}\\
 \mathfrak b(y,z)
 &:=\int_0^Ty_t^{\mathsf T}C_tz_t\dd t.
 \label{eq:b-form}
\end{align}
By \eqref{eq:least-control-energy}, the quadratic part of the
cost of displacing the player's mean by $y$, with the population
mean held fixed, is given by
\begin{equation}
 \frac12\mathfrak a(y,y)
 =\min_{u:\,\dot y=Ay+Bu}\left\{
 \frac12\int_0^T(u_t^{\mathsf T}R_tu_t+y_t^{\mathsf T}\overline Q_ty_t)\dd t
 +\frac12y_T^{\mathsf T}Hy_T\right\}.
 \label{eq:energy-form-diagonal-interpretation}
\end{equation}
The minimum is attained by $u^y$ in \eqref{eq:reachable-mean-control}.
In particular, $\mathfrak a(y,y)/2$ includes both the cost of the
control increment and the running and terminal quadratic state
costs. The quantity $\mathfrak b(y,y)$ is the squared $C$-weighted
$L^2$ norm of $y$. We use the same notation $\mathfrak b$ for its
extension to $L^2(0,T;\R^d)$.

The derivative of $\mathfrak a(y,y)/2$ in the direction $z$ is
$\mathfrak a(y,z)$. The corresponding contribution of the cross
term in \eqref{eq:tracking-expansion} is
$-\theta_r\mathfrak b(m,z)$, where
\begin{equation}
 \theta_r:=\gamma r\quad \text{is called the {\it effective coupling}}.
 \label{eq:effective-coupling}
\end{equation}
The generalized eigenfunctions of $\mathfrak a$ with respect to
$\mathfrak b$ will therefore allow us to solve the consistency
equation one coefficient at a time. We first state the spectral
result that we need.

\begin{lemma}[Generalized spectrum and variational threshold]
\label{lem:generalized-spectrum}
Under \textup{(\ref{ass:A1})}--\textup{(\ref{ass:A3})}, $\mathfrak a$ is a continuous,
coercive, symmetric bilinear form on $\mathcal H$.  Its norm is equivalent
to the usual $H^1$ norm.  Define
\begin{equation}
 \Lambda_0:=\inf_{y\in\mathcal H\setminus\{0\}}
       \frac{\mathfrak a(y,y)}{\mathfrak b(y,y)}.
 \label{eq:first-eigenvalue}
\end{equation}
Then $\Lambda_0>0$, the infimum is attained, and
\begin{equation}
 \Lambda_0
 =\min\{\mathfrak a(y,y):y\in\mathcal H,
                         \ \mathfrak b(y,y)=1\}.
 \label{eq:first-eigenvalue-normalized}
\end{equation}
There is a sequence, repeated according to multiplicity,
\begin{equation}
 0<\Lambda_0\leq\Lambda_1\leq\Lambda_2\leq\cdots,
 \qquad \Lambda_n\longrightarrow\infty,
 \label{eq:generalized-spectrum}
\end{equation}
with nonzero eigenfunctions $y_n\in\mathcal H$ satisfying
\begin{equation}
 \mathfrak a(y_n,z)=\Lambda_n\mathfrak b(y_n,z)
 \qquad\text{for every }z\in\mathcal H.
 \label{eq:weak-eigenproblem}
\end{equation}
The eigenfunctions form a complete orthogonal system in the
$\mathfrak a$ inner product.
\end{lemma}

The lowest eigenvalue determines when the form
$\mathfrak a-\lambda\mathfrak b$ loses coercivity. Indeed, by
\eqref{eq:first-eigenvalue},
$\mathfrak b(y,y)\leq\mathfrak a(y,y)/\Lambda_0$. For
$0\leq\lambda<\Lambda_0$ this gives
\[
 \mathfrak a(y,y)-\lambda\mathfrak b(y,y)
 \geq (1-\lambda/\Lambda_0)\mathfrak a(y,y).
\]
For $\lambda<0$ the left-hand side is at least $\mathfrak a(y,y)$.
To see that the threshold is sharp, take a lowest eigenfunction $z$
with $\mathfrak b(z,z)=1$. The left-hand side at $z$ is exactly
$\Lambda_0-\lambda$.

\begin{corollary}[Coercivity threshold]
\label{cor:coercivity-threshold}
Under the assumptions of Lemma~\ref{lem:generalized-spectrum},
the form $\mathfrak a-\lambda\mathfrak b$ is coercive on
$\mathcal H$ if and only if $\lambda<\Lambda_0$. At
$\lambda=\Lambda_0$ it is nonnegative and vanishes on the
lowest eigenspace. For $\lambda>\Lambda_0$ it is negative on
every nonzero element of that eigenspace.
\end{corollary}

\subsubsection{The best response to a given mean}
For a given mean $m$, the representative player faces a
finite-horizon LQ control problem. We obtain the value function
and the optimal control by completing the square. For a related
verification argument in an $N$-player game, see Cohen and
Jian~\cite{coh-jia2026}.

\begin{proposition}[Value function and best response for a given mean]
\label{prop:riccati-best-response}
Under \textup{(\ref{ass:A1})}--\textup{(\ref{ass:A2})}, for a deterministic
$m\in L^2(0,T;\R^d)$, let $P,\xi^m,\chi^m$ solve the backward ODEs
\begin{subequations}
\label{eq:frozen-mean-value-system}
\begin{align}
 -\dot P_t
 &=A_t^{\mathsf T}P_t+P_tA_t-P_tD_tP_t+Q_t+\gamma C_t,
 &P_T&=H,
 \label{eq:riccati}\\
 -\dot\xi_t^m
 &=(A_t-D_tP_t)^{\mathsf T}\xi_t^m+P_tb_t-f_t-\theta_r C_tm_t,
 &\xi_T^m&=-h,
 \label{eq:riccati-affine-equation}\\
 -\dot\chi_t^m
 &=(\xi_t^m)^{\mathsf T}b_t
 +\frac12\operatorname{tr}(P_t\Sigma_t\Sigma_t^{\mathsf T})
 -\frac12(\xi_t^m)^{\mathsf T}D_t\xi_t^m
 +\frac{\gamma r^2}{2}m_t^{\mathsf T}C_tm_t,
 &\chi_T^m&=0.
 \label{eq:riccati-constant-equation}
\end{align}
\end{subequations}
These equations have unique bounded solutions, with $P$ symmetric
and nonnegative definite. Denote by $V^m(t,x)$ the value of the
control problem on $[t,T]$ with initial state $x$ at time $t$
and prescribed population mean $m$. Then
\begin{equation}
 V^m(t,x)=\frac12x^{\mathsf T}P_tx+(\xi_t^m)^{\mathsf T}x+\chi_t^m.
 \label{eq:frozen-mean-value-function}
\end{equation}
For any player $i$ and every admissible $\alpha$,
\begin{align}
 J_r^i(\alpha;m)
 =\E[V^m(0,\zeta)]
 +\frac12\E\int_0^T
 \left|R_t^{1/2}\left[
 \alpha_t+R_t^{-1}B_t^{\mathsf T}(P_tX_t^\alpha+\xi_t^m)
 \right]\right|^2\dd t.
 \label{eq:frozen-mean-square-completion}
\end{align}
Hence the unique best response is
\begin{equation}
 \alpha_t^m=-R_t^{-1}B_t^{\mathsf T}(P_tX_t^m+\xi_t^m).
 \label{eq:riccati-best-response}
\end{equation}
Here $X^m=X^{\alpha^m}$. Setting $F=A-DP$ and taking expectations,
we see that $\mu_t^m=\E[X_t^m]$ satisfies
\begin{equation}
 \dot\mu_t^m=F_t\mu_t^m+b_t-D_t\xi_t^m,
 \qquad \mu_0^m=\bar x_0.
 \label{eq:riccati-best-response-mean}
\end{equation}
\end{proposition}

\subsubsection{Equilibrium classification}
\label{subsec:frozen-mean-classification}

We now use the first-order condition for the player's mean path
to characterize the fixed points of $m\mapsto\mu^m$. First, we
vary the player's mean in a direction $z\in\mathcal H$ with $m$
held fixed. We then impose $\mu^m=m=q+y$. The contribution of the
tracking term to the first variation through the prescribed mean
is then $-\theta_r\mathfrak b(q,z)-\theta_r\mathfrak b(y,z)$.
Only the second term involves the unknown $y$. To collect the
remaining terms, define
\begin{align}
 \mathcal L_0(z)
 &:=\int_0^T (f_t-\overline Q_t q_t)^{\mathsf T}z_t\dd t
          +(h-Hq_T)^{\mathsf T}z_T,
 \label{eq:affine-source-zero}\\
 \mathcal L_\theta(z)&:=\mathcal L_0(z)+\theta\mathfrak b(q,z),
 \qquad z\in\mathcal H,\quad\theta\in\R.
 \label{eq:affine-source}
\end{align}

Here $-\mathcal L_0(z)$ is the derivative of the player's
mean cost at $q$ in direction $z$ when the tracking target is zero.
Holding the population mean fixed at $q$ changes this derivative to
$-\mathcal L_{\theta_r}(z)$.  When $Q\succeq0$,
$(\Lambda_n^Q)$ denotes the sequence of generalized eigenvalues obtained by using
$Q$ in place of $\overline Q$ in \eqref{eq:a-form}.

\begin{proposition}[Spectral classification of the tracking MFG]
\label{prop:lq-mfe}
Under \textup{(\ref{ass:A1})}--\textup{(\ref{ass:A3})}, the following statements hold.
\begin{enumerate}[label=\textup{(\roman*)}]
 \item For a prescribed mean $m$, the mean of the optimally controlled
       state satisfies
       \begin{equation}
        \mathfrak a(\mu^m-q,z)-\theta_r\mathfrak b(m,z)
        =\mathcal L_0(z),
        \qquad z\in\mathcal H.
        \label{eq:tracking-mean-best-response}
       \end{equation}
 \item A path $m=q+y$ is an equilibrium mean if and only if
       \begin{equation}
        \mathfrak a(y,z)-\theta_r\mathfrak b(y,z)
        =\mathcal L_{\theta_r}(z),
        \qquad z\in\mathcal H.
        \label{eq:riccati-mfg-weak-equation}
       \end{equation}
 \item If $\theta_r\notin\{\Lambda_n:n\geq0\}$, there is a unique MFNE.
       For an $\mathfrak a$-orthonormal eigenbasis $(e_n)$, its mean is
       \begin{equation}
        m=q+\sum_{n=0}^\infty
        \frac{\mathcal L_{\theta_r}(e_n)}
             {1-\theta_r/\Lambda_n}\,e_n,
        \label{eq:affine-spectral-solution}
       \end{equation}
       with convergence in $H^1$.
 \item If $\theta_r=\Lambda_n$ for some $n$, an MFNE exists if and only if
       \begin{equation}
        \mathcal L_{\theta_r}(z)=0
        \quad\text{for every }z\in\mathcal E_{\theta_r},
        \qquad
        \mathcal E_{\lambda}
        :=\{z\in\mathcal H:
                    \mathfrak a(z,w)=\lambda\mathfrak b(z,w)
                    \text{ for all }w\in\mathcal H\}.
        \label{eq:resonant-means}
       \end{equation}
       When compatibility holds, omit the resonant coefficients in
       \eqref{eq:affine-spectral-solution} and add an arbitrary element of
       $\mathcal E_{\theta_r}$.  These are all equilibrium means.
 \item Let $P$ be the bounded symmetric solution of the player's
       Riccati equation \eqref{eq:riccati}.
       Each equilibrium mean $m$ has the unique associated profile
       \begin{equation}
        \alpha_t^{i,m,*}
        =-R_t^{-1}B_t^{\mathsf T}P_t(X_t^{i,m,*}-m_t)
        +R_t^{-1}B_t^{\mathsf T}D_t^{-1}
             (\dot m_t-A_tm_t-b_t).
        \label{eq:resonant-control}
       \end{equation}
\end{enumerate}
\end{proposition}

To see the role of the spectrum, choose $z=e_n$ in
\eqref{eq:riccati-mfg-weak-equation}, where
$\mathfrak a(e_n,e_n)=1$. Denoting by $c_n=\mathfrak a(y,e_n)$
the coefficient of the displacement $y$ along $e_n$, we obtain
\[
 \left(1-\frac{\theta_r}{\Lambda_n}\right)c_n
       =\mathcal L_{\theta_r}(e_n).
\]
If $\theta_r\ne\Lambda_n$, this equation determines $c_n$.
If $\theta_r=\Lambda_n$, a case we refer to as \emph{resonance},
the coefficient of $c_n$ vanishes. Thus, either the equation is
inconsistent or $c_n$ is arbitrary. The compatibility condition
\eqref{eq:resonant-means} accounts for all eigenfunctions
corresponding to the same eigenvalue.

Two special cases follow from Proposition~\ref{prop:lq-mfe}.
For centered data, $q=0$ and $\mathcal L_{\theta_r}=0$.
Thus \eqref{eq:riccati-mfg-weak-equation} is homogeneous.
The zero mean always solves it, and its nonzero solutions are
exactly the eigenfunctions with eigenvalue $\theta_r$.

Next, suppose that $Q_t\succeq0$ for every $t$. Replacing
$\overline Q$ by $Q$ in \eqref{eq:a-form} leaves a coercive form
by Lemma~\ref{lem:generalized-spectrum}. Adding back
$\gamma\mathfrak b$ leaves the eigenfunctions unchanged and
increases each eigenvalue by $\gamma$. Thus
$\Lambda_n=\Lambda_n^Q+\gamma$ with $\Lambda_n^Q>0$.
Since $\theta_r=\gamma r$, resonance occurs precisely when
$\gamma(r-1)=\Lambda_n^Q$ for some $n$, which requires $r>1$.

\begin{corollary}[Centered data and nonnegative state costs]
\label{cor:lq-mfe-special-cases}
Under the assumptions of Proposition~\ref{prop:lq-mfe}, the following
statements hold.
\begin{enumerate}[label=\textup{(\roman*)}]
 \item
       Suppose the data are centered as in \eqref{eq:centered-data}.
       Then $m\equiv0$ is always an equilibrium mean. If $\theta_r\notin\{\Lambda_n:n\geq0\}$, it is the only equilibrium
       mean. If $\theta_r=\Lambda_n$ for some $n$, the set of
       equilibrium means is exactly $\mathcal E_{\theta_r}$.

 \item
       Suppose $Q_t\succeq0$ for every $t\in[0,T]$. The data need
       not be centered. For every $\gamma>0$ and $0\leq r\leq1$,
       the MFNE exists and is unique. For $r>1$, it also exists
       uniquely unless
       \begin{equation}
        \gamma(r-1)=\Lambda_n^Q
        \qquad\text{for some }n\geq0.
        \label{eq:tracking-resonance}
       \end{equation}
       At such a value, the compatibility condition
       \eqref{eq:resonant-means} determines whether there are no
       equilibria or infinitely many.
\end{enumerate}
\end{corollary}%

\begin{trackingcontinuation}[continued, equilibrium mean]
 The eigenvalue problem reduces to
\[
 -z''+z=\Lambda z,\qquad z(0)=0,\qquad z'(T)=0.
\]
Thus $\Lambda_n=1+(2n+1)^2$ for $n\geq0$, and $e$ spans the first
eigenspace. Since $\theta_r=3$ lies strictly between $2$ and $10$,
the equilibrium is unique. Here $q=0$ and
$\mathcal L_{\theta_r}(z)=-\mathfrak b(e,z)$, so the right-hand
side vanishes on every other eigenspace. Substituting $m^*=a e$ into
\eqref{eq:riccati-mfg-weak-equation} gives $(2-3)a=-1$.
Hence $m^*=e$.
\end{trackingcontinuation}

\subsubsection{The Riccati threshold and a forward equation for the mean}
We next study the computation of the equilibrium mean.
By Proposition~\ref{prop:lq-mfe}, the mean is unique whenever
$\theta_r$ lies outside the spectrum. Substituting the best
response into the state equation and taking expectations gives
\[
 \dot m_t=A_tm_t+b_t-D_t(P_tm_t+\xi_t^m).
\]
Although $m_0=\bar x_0$ is given, we cannot solve this equation
forward directly, since $\xi_t^m$ depends on the values of $m$ on
$[t,T]$. To see this, set $\eta_t=P_tm_t+\xi_t^m$. It follows
from \eqref{eq:frozen-mean-value-system} that
\[
 \begin{aligned}
  \dot m_t &= A_tm_t+b_t-D_t\eta_t,
  & m_0 &= \bar x_0,\\
  -\dot\eta_t &= A_t^{\mathsf T}\eta_t
                 +(\overline Q_t-\theta_r C_t)m_t-f_t,
  & \eta_T &= Hm_T-h.
 \end{aligned}
\]
In view of the terminal condition $\eta_T=Hm_T-h$, we look for
an affine relation of the form
\[
 \eta_t=S_tm_t+\rho_t,
\]
where $S$ and $\rho$ can be computed independently of $m$.
Substituting this expression into the first equation then gives
a forward ordinary differential equation (ODE) for $m$. The next
proposition shows that the Riccati equation for $S$ has a bounded
solution on $[0,T]$ precisely when $\theta_r<\Lambda_0$.
By Corollary~\ref{cor:coercivity-threshold}, this is exactly the
range in which the form in \eqref{eq:riccati-mfg-weak-equation}
is coercive.
In particular, when $\theta_r$ lies strictly between two consecutive
distinct eigenvalues, the mean is unique although this construction
does not apply on the entire horizon.

\begin{proposition}[Riccati threshold and forward representation]
\label{prop:subcritical-forward-riccati}
Assume \textup{(\ref{ass:A1})}--\textup{(\ref{ass:A3})}. Keep $\overline Q$ fixed and,
for $\lambda\in\R$, consider the matrix Riccati equation
\begin{equation}
 -\dot S_t^\lambda
 =A_t^{\mathsf T}S_t^\lambda+S_t^\lambda A_t
  -S_t^\lambda D_tS_t^\lambda+\overline Q_t-\lambda C_t,
 \qquad S_T^\lambda=H.
 \label{eq:parameter-riccati}
\end{equation}
Then
\begin{equation}
 \text{\eqref{eq:parameter-riccati} has a bounded symmetric solution
 on $[0,T]$}
 \quad\Longleftrightarrow\quad \lambda<\Lambda_0.
 \label{eq:riccati-threshold-characterization}
\end{equation}
For $\lambda=0$, we recover the Riccati matrix $S^0=P$ of the
individual optimization problem.

If $\theta_r<\Lambda_0$, take $\lambda=\theta_r$ and solve backward
for $S^{\theta_r}$ and then for $\rho^{\theta_r}$, where
\begin{equation}
 -\dot\rho_t^{\theta_r}
 =(A_t-D_tS_t^{\theta_r})^{\mathsf T}\rho_t^{\theta_r}
  +S_t^{\theta_r}b_t-f_t,
 \qquad \rho_T^{\theta_r}=-h.
 \label{eq:affine-decoupling-vector}
\end{equation}
The unique equilibrium mean is then obtained by solving
\begin{equation}
 \dot m_t=(A_t-D_tS_t^{\theta_r})m_t+b_t-D_t\rho_t^{\theta_r},
 \qquad m_0=\bar x_0.
 \label{eq:affine-forward-mean}
\end{equation}
The affine term in the player's best response is
\begin{equation}
 \xi_t^m=(S_t^{\theta_r}-P_t)m_t+\rho_t^{\theta_r}.
 \label{eq:xi-decoupling}
\end{equation}
\end{proposition}

Notice that $P=S^0$ is well defined on $[0,T]$ for all the games
under consideration. In particular, the player has a well-defined
best response to each prescribed $m$ even when $S^{\theta_r}$ fails
to exist on the entire interval. The following example illustrates
this distinction.

\begin{trackingcontinuation}[continued, forward equation]
Recall that $\theta_r=3$ and $\Lambda_0=2$. For $S=S^{\theta_r}$,
equation \eqref{eq:parameter-riccati} becomes
$-\dot S=-S^2-2$ with $S_T=0$. Solving backward gives
\[
 S_t=-\sqrt{2}\tan\!\bigl(\sqrt{2}(T-t)\bigr),\qquad
 T-\frac{\pi}{2\sqrt{2}}<t\leq T.
\]
The pole at $T-\pi/(2\sqrt{2})>0$ prevents this construction from
reaching time zero, even though $m^*=e$ is smooth on $[0,T]$.
\end{trackingcontinuation}

\section{Coalitional deviations and robustness}
\label{sec:coalitions}

In this section we fix an MFNE $(\boldsymbol\alpha^*,m^*)$ as
characterized in Section~\ref{sec:mfne} and study the gains from
joint deviations. We introduce the three blocking criteria and the
robustness radius in Subsection~\ref{sec:definitions}. In
Subsection~\ref{subsec:tracking-continuum-radius} we first determine
the maximal average gain of a coalition of a given mass. We use
this result to compute the robustness radius and to estimate how
far a coalition can move the population mean while profiting.
The proofs are given in Section~\ref{sec:proof-coalitions}.

\subsection{Admissible deviations and blocking criteria}
\label{sec:definitions}

Let $S\in\mathcal I$ be a coalition of mass $s=\ell(S)>0$.
Its members may agree in advance on the control rule of each
member. As in the individual optimization problem, each member
observes only her own initial state and Brownian motion. An
\emph{admissible deviation} by $S$ is a strongly measurable map
\[
 S\ni i\longmapsto\beta^i\in\mathcal A
\]
such that
\begin{equation}
 \int_S\|\beta^i\|_{\mathcal A}^2\dd\ell(i)<\infty.
 \label{eq:lq-coalition-integrability}
\end{equation}
We denote the space of these deviations by
$\mathcal A_S:=L^2(S,\mathcal I|_S,\ell|_S;\mathcal A)$.
Thus, a deviation $\boldsymbol\beta=(\beta^i)_{i\in S}$ specifies
a possibly different control for each member, up to null sets.
Equivalently, one can choose an
$\mathcal I|_S\otimes\operatorname{Prog}(\mathbb F)$-measurable
representative satisfying \eqref{eq:lq-coalition-integrability}.

The players outside $S$ continue to use their equilibrium controls.
By \eqref{eq:lq-population-mean}, the population mean under the
new profile is
\[
m_t^{S,\boldsymbol\beta}
 :=\int_{I\setminus S}\E[X_t^{i,\alpha^{i,*}}]\dd\ell(i)
  +\int_S\E[X_t^{i,\beta^i}]\dd\ell(i).
\]
In evaluating the cost of member $i$, we therefore replace the
target $rm^*$ by $rm^{S,\boldsymbol\beta}$. The change in her
expected cost is
\begin{equation}
\Delta^i(S,\boldsymbol\beta\mid\boldsymbol\alpha^*)
 :=J_r^i(\beta^i;m^{S,\boldsymbol\beta})
  -J_r^i(\alpha^{i,*};m^*).
 \label{eq:general-cost-change}
\end{equation}
Averaging over $S$, we obtain
\[
 \overline\Delta_S(\boldsymbol\beta)
 :=\frac1s\int_S
   \Delta^i(S,\boldsymbol\beta\mid\boldsymbol\alpha^*)\dd\ell(i).
\]
When the deviation is clear from the context, we write $\Delta^i$
and $\overline\Delta_S$. The gain of member $i$ is $-\Delta^i$,
and the average gain per member is $-\overline\Delta_S$.

\begin{definition}[Blocking conventions at gain tolerance $\delta$]
\label{def:blocks}
Fix $\delta\geq0$. A deviation by a coalition $S$ is
\begin{enumerate}[label=\textup{(\roman*)}]
 \item an \emph{Aumann-strict block} if $\Delta^i<-\delta$ for
       $\ell$-almost every $i\in S$;
 \item a \emph{Pareto block} if $\Delta^i\leq0$ for $\ell$-almost
       every $i\in S$ and $\overline\Delta_S<-\delta$;
 \item an \emph{aggregate}, or \emph{transferable-utility}, block if
       $\overline\Delta_S<-\delta$.
\end{enumerate}
The transfer interpretation in \textup{(iii)} assumes quasilinear
side payments.
\end{definition}

We measure the tolerance per member in order to compare coalitions
of different sizes. Under criterion \textup{(i)}, almost every
member must gain more than $\delta$. Under \textup{(ii)} and
\textup{(iii)}, the total gain must exceed $s\delta$. At zero
tolerance, \textup{(ii)} requires that almost every member be at
least as well off as at equilibrium and that a set of members of
positive mass be strictly better off.

\begin{definition}[$\kappa$-strong MFNE at tolerance $\delta$]
\label{def:kappa-strong}
Fix $\kappa\in[0,1]$ and $\delta\geq0$. Denote the criteria in
Definition~\ref{def:blocks} by $\mathrm A$, $\mathrm P$, and
$\mathrm{TU}$, respectively. For $\mathsf X\in\{\mathrm A,\mathrm P,
\mathrm{TU}\}$, an MFNE $(\boldsymbol\alpha^*,m^*)$ is
\emph{$\kappa$-strong at tolerance $\delta$ under criterion $\mathsf X$}
if no measurable coalition
$S$ with $0<\ell(S)\leq\kappa$ admits an $\mathsf X$-block at
tolerance $\delta$.
\end{definition}

Notice that each player's equilibrium control must still be an
exact best response to $m^*$. At $\kappa=0$ there is no coalition
of positive mass to consider, so every MFNE is $0$-strong at every
tolerance. At $\kappa=1$ and $\delta=0$, the Aumann-strict criterion
rules out any joint deviation that strictly benefits almost every
member of the deviating coalition.

Unless otherwise stated, \emph{$\kappa$-strong} refers to the
Aumann-strict convention, \emph{coalitionally robust} refers to the
Pareto convention, and an omitted tolerance means $\delta=0$.

\begin{definition}[Coalitional robustness radius]
\label{def:radius}
For an ordinary MFNE $\boldsymbol\alpha^*$, its robustness radius at
tolerance $\delta$ under convention $\mathsf X$ is
\begin{equation}
 \cR_{\mathsf X}^{\delta}(\boldsymbol\alpha^*)
 :=\sup\bigl\{\kappa\in[0,1]:
   \boldsymbol\alpha^* \text{ is $\kappa$-strong at tolerance $\delta$
   in sense $\mathsf X$}\bigr\}.
 \label{eq:radius-definition}
\end{equation}
We write $\cR_{\mathsf X}:=\cR_{\mathsf X}^{0}$ and take the Pareto
radius as our primary measure of coalitional robustness.
\end{definition}

If an MFNE is $\kappa$-strong at tolerance $\delta$, it is also
$\kappa'$-strong at tolerance $\delta'$ for $0\leq\kappa'\leq\kappa$
and $\delta'\geq\delta$. Moreover, every Aumann-strict block is a
Pareto block, and every Pareto block is an aggregate block. Hence
\begin{equation}
\cR_{\mathrm{TU}}^{\delta}
 \leq\cR_{\mathrm P}^{\delta}
 \leq\cR_{\mathrm A}^{\delta}.
 \label{eq:radius-order}
\end{equation}
We say that the radius is \emph{attained} if the equilibrium is
$\kappa$-strong at $\kappa=\cR_{\mathsf X}^{\delta}$ under the
same criterion and tolerance. We show below that, in the tracking
game, the radius is attained and both inequalities in
\eqref{eq:radius-order} are equalities.

\subsection{Coalition gains, robustness radii, and mean displacements}
\label{subsec:tracking-continuum-radius}

The entire spectrum enters the consistency equation in
Section~\ref{sec:mfne}. For the comparison of a coalition's
tracking cost with the cost of displacing its members' states,
the lowest eigenvalue plays a special role. Indeed, by
\eqref{eq:first-eigenvalue-normalized}, the least quadratic cost
of a displacement $y$ with $\mathfrak b(y,y)=1$ is $\Lambda_0/2$.
We first show how an optimization problem over a family of
controls indexed by the members of the coalition reduces to an
optimization problem over a single deterministic path.

\subsubsection{The largest gain at a given coalition mass}
\label{sssec:tracking-gain-by-mass}

Fix an equilibrium $(\boldsymbol\alpha^*,m^*)$ and a measurable
coalition $S$ of mass $s=\ell(S)>0$. Its greatest possible
average saving per member is
\[
 G_S:=\sup_{\boldsymbol\beta\in\mathcal A_S}
           \bigl[-\overline\Delta_S(\boldsymbol\beta)\bigr].
\]
In computing this supremum we impose no restriction on the
individual gains. We first prescribe the change
$M=m^{S,\boldsymbol\beta}-m^*$ in the population mean. Since
only the members of $S$ deviate, the average change in their
expected states must be $M/s$. The following proposition shows
that it is optimal for each member to displace her state by
exactly this amount.

\begin{proposition}[The cost of a prescribed change in the mean]
\label{prop:prescribed-mean-impact}
Fix an equilibrium $(\boldsymbol\alpha^*,m^*)$, a coalition $S$ of mass
$s>0$, and a prescribed change $M\in\mathcal H$ in the population mean.
Write $\|M\|_C^2=\mathfrak b(M,M)$ and set
$\lambda_s:=\gamma(2rs-r^2s^2)$ and $c_r:=\theta_r(r-1)$.
The minimum of $\overline\Delta_S$ over deviations that produce $M$ is
\begin{equation}
 \begin{aligned}
 F_s(M)&:=\min_{\substack{\boldsymbol\beta\in\mathcal A_S\\
                 m^{S,\boldsymbol\beta}-m^*=M}}
                 \overline\Delta_S(\boldsymbol\beta)\\
 &=\frac{\mathfrak a(M,M)-\lambda_s\|M\|_C^2}{2s^2}
 +c_r\mathfrak b(m^*,M).
 \end{aligned}
 \label{eq:impact-at-mean}
\end{equation}
The minimum is attained by setting $\beta^i=\alpha^{i,*}+u^{M/s}$
for each $i\in S$, where the increment is given by
\eqref{eq:reachable-mean-control}. For this deviation,
$\Delta^i=F_s(M)$ for every member. Consequently, under each of
the three criteria, a block at tolerance $\delta$ can induce $M$
if and only if $F_s(M)<-\delta$.
\end{proposition}

In particular, the identity of the members of $S$ enters the
minimum only through $s=\ell(S)$. Optimizing over $M$, we obtain
\[
 G(s):=G_S=\sup_{M\in\mathcal H}\bigl[-F_s(M)\bigr].
\]
Since all the members can attain the gain $-F_s(M)$ simultaneously,
a coalition of mass $s$ can block at tolerance $\delta$ if and only if
$G(s)>\delta$. To compute $G(s)$ we expand $M$ in the eigenbasis
of Lemma~\ref{lem:generalized-spectrum}. This allows us to minimize
\eqref{eq:impact-at-mean} separately in each coordinate.

\begin{proposition}[Spectral formula for the coalition gain]
\label{prop:continuum-gain-by-mass}
Let $(e_n)_{n\geq0}$ be an $\mathfrak a$-orthonormal generalized
eigenbasis. Put $b_n:=c_r\mathfrak b(m^*,e_n)$.
If $\lambda_s<\Lambda_0$, then
\begin{equation}
 G(s)=\frac{s^2}{2}\sum_{n\geq0}
       \frac{b_n^2}{1-\lambda_s/\Lambda_n}.
 \label{eq:continuum-gain-by-mass}
\end{equation}
If $\lambda_s>\Lambda_0$, then $G(s)=+\infty$.
If $\lambda_s=\Lambda_0$, the gain is infinite whenever $b_n\ne0$
for some $n$ with $\Lambda_n=\Lambda_0$. If $b_n=0$ for all such $n$,
\eqref{eq:continuum-gain-by-mass} holds with the sum restricted to
$\Lambda_n>\Lambda_0$.

For small coalition mass $s$, the gain per member satisfies
\begin{equation}
G(s)=G_*s^2+O(s^3)\quad\text{as }s\downarrow0,
 \qquad
 G_*:=\frac12\sum_{n\geq0}b_n^2
 =\frac{c_r^2}{2}\sup_{0\ne z\in\mathcal H}
   \frac{\mathfrak b(m^*,z)^2}{\mathfrak a(z,z)}.
 \label{eq:continuum-small-coalition-gain}
\end{equation}
In \trackingcase{different}, $G_*>0$. In the other two cases,
$G(s)=0$ for all sufficiently small $s$.
\end{proposition}

In the following example, we compute explicitly the maximal
average gain and the corresponding displacement of the population
mean. The example illustrates the quadratic dependence of both
quantities on the coalition mass as it tends to zero. Moreover,
it shows that the maximal average gain need not increase with
the coalition mass. In particular, a smaller coalition may
block the equilibrium at a tolerance for which the entire
population cannot.

\begin{trackingcontinuation}[continued, coalition gain]
Here $\mathfrak b(e,e)=1$ and $\mathfrak a(e,e)=2$, so the first
normalized eigenfunction in \eqref{eq:continuum-gain-by-mass} is
$e_0=e/\sqrt{2}$. Only this mode contributes to the gain, since
$m^*=e$ and $\lambda_s=6s-9s^2\leq1<\Lambda_0$. Put
$p_3(s)=2-\lambda_s=1+(1-3s)^2$. For a population mean shift
$M=xe$, equation \eqref{eq:impact-at-mean} gives
\[
 F_s(xe)=6x+\frac{p_3(s)}{2s^2}x^2,\qquad
 x_*=-\frac{6s^2}{p_3(s)},\qquad
 G(s)=\frac{18s^2}{p_3(s)}.
\]
In particular, $G_*=9$. To determine the mass that maximizes
the average gain, observe that
\[
 \frac{1}{G(s)}=\frac14+\left(\frac{1}{3s}-\frac12\right)^2.
\]
Hence $G$ attains its maximum of $4$ at $s=2/3$ and then decreases
to $G(1)=18/5$.
Thus, for $18/5\leq\delta<4$, a coalition of mass $2/3$ can
block although the entire population cannot.
\end{trackingcontinuation}

\subsubsection{The robustness radii}
\label{sssec:tracking-radius-classification}

As Example~\ref{ex:running-tracking} illustrates, $G$ need not
be increasing. In particular, the inequality $G(\kappa)\leq\delta$
alone does not imply that the equilibrium is $\kappa$-strong at
tolerance $\delta$. We need $G(s)\leq\delta$ for every
$s\in(0,\kappa]$. In \trackingcase{equal}, the lowest eigenvalue determines the robustness radius.\footnote{See \eqref{eq:tracking-radius-polynomial} for the dependence of the critical coalition mass on $\Lambda_0$ and \eqref{eq:tracking-sharp-common-block} for the construction of a deviation along a lowest eigenfunction that attains the lower bound.}

Indeed, in this case $c_r\mathfrak b(m^*,M)=0$, so only the
quadratic term in \eqref{eq:impact-at-mean} remains. By
Corollary~\ref{cor:coercivity-threshold}, this term is
nonnegative for every displacement if $\lambda_s\leq\Lambda_0$.
If $\lambda_s>\Lambda_0$, a coalition can obtain an arbitrarily
large gain by scaling a lowest eigenfunction. Thus a coalition of mass $s$ can block at any finite tolerance
if and only if $\gamma(2rs-r^2s^2)>\Lambda_0$.

\begin{theorem}[Coalitional robustness radii for the tracking game]
\label{thm:lq-radius}
Assume \textup{(\ref{ass:A1})}--\textup{(\ref{ass:A3})} and fix
an MFNE $(\boldsymbol\alpha^*,m^*)$. For every finite tolerance
$\delta\geq0$, the three blocking criteria give the same robustness
radius. For each $\mathsf X\in\{\mathrm A,\mathrm P,\mathrm{TU}\}$,
the radius is attained and is given by
\[
 \cR_{\mathsf X}^{\delta}(\boldsymbol\alpha^*)
 =\min\{1,\inf\{s\in(0,1]:G(s)>\delta\}\},
 \qquad \inf\varnothing=+\infty.
\]
The three cases in Subsection~\ref{subsec:tracking-model} give the following explicit formulas.
\begin{description}[leftmargin=3.4em,labelsep=.6em]
 \item[\ref{case:tracking-none}] No mean-field interaction. Then
       \[
        \cR_{\mathrm A}^{\delta}(\boldsymbol\alpha^*)
        =\cR_{\mathrm P}^{\delta}(\boldsymbol\alpha^*)
        =\cR_{\mathrm{TU}}^{\delta}(\boldsymbol\alpha^*)=1.
       \]

 \item[\ref{case:tracking-equal}] Target equals the equilibrium mean. Define
       \begin{equation}
        \cR_r^*:=
        \begin{cases}
         1,&\Lambda_0\geq\gamma,\\[1mm]
         \displaystyle
         \min\left\{1,
          \frac{1-\sqrt{1-\Lambda_0/\gamma}}{r}\right\},
            &0<\Lambda_0<\gamma.
        \end{cases}
        \label{eq:tracking-critical-radius}
       \end{equation}
       Then
       \begin{equation}
        \cR_{\mathrm A}^{\delta}(\boldsymbol\alpha^*)
        =\cR_{\mathrm P}^{\delta}(\boldsymbol\alpha^*)
        =\cR_{\mathrm{TU}}^{\delta}(\boldsymbol\alpha^*)=\cR_r^*,
        \label{eq:tracking-full-radius}
       \end{equation}
       and no coalition of mass at most $\cR_r^*$ can block.
       For $r=1$, this formula applies to every equilibrium mean
       and reduces to
       \begin{equation}
        \cR_1^*=
        \begin{cases}
         1,&\Lambda_0\geq\gamma,\\[1mm]
         1-\sqrt{1-\Lambda_0/\gamma},&0<\Lambda_0<\gamma.
        \end{cases}
        \label{eq:matched-tracking-radius}
       \end{equation}

 \item[\ref{case:tracking-different}] Target differs from the equilibrium mean. Then
       \begin{equation}
        \cR_{\mathrm A}^{0}(\boldsymbol\alpha^*)
        =\cR_{\mathrm P}^{0}(\boldsymbol\alpha^*)
        =\cR_{\mathrm{TU}}^{0}(\boldsymbol\alpha^*)=0.
        \label{eq:tracking-zero-radius}
       \end{equation}
       More precisely, let $J\subset(0,T)$ be any open interval on
       which $m^*$ is not identically zero. Every coalition of
       positive mass can strictly lower the cost of each member
       by a common deterministic control increment that leaves
       the controls and state paths unchanged outside $J$.
       For each $\delta>0$, the radius is strictly positive.
       Its behavior as $\delta\downarrow0$ is given in
       Theorem~\ref{thm:continuum-tolerance-radius}.

\end{description}
\end{theorem}

At resonance, two equilibria of the same game can have different
robustness radii. To see this for centered data, recall from
Corollary~\ref{cor:lq-mfe-special-cases}\textup{(i)} that the zero
mean is always an equilibrium mean and that the nonzero equilibrium
means, when they exist, are precisely the nonzero elements of
$\mathcal E_{\theta_r}$. When $r>0$, the zero mean always falls under
\trackingcase{equal}. A nonzero mean falls under
\trackingcase{equal} for $r=1$ and under \trackingcase{different}
for $r\ne1$. Applying
Theorem~\ref{thm:lq-radius} to each mean gives the following
conclusion.

\begin{corollary}[Robustness of equilibria with centered data]
\label{cor:centered-spectrum-radii}
Assume \eqref{eq:centered-data}. If $r=0$, the unique equilibrium
mean is zero and all three radii are one. For $r>0$, the equilibrium
with zero mean has radius $\cR_r^*$ at every finite tolerance.
It is the unique equilibrium away from resonance.

At resonance, if $r=1$, every equilibrium has radius $\cR_1^*$
at every finite tolerance. If $r\ne1$, each equilibrium with
nonzero mean has radius zero at $\delta=0$ and a strictly positive
radius at every $\delta>0$.
\end{corollary}

To illustrate this distinction, take the data of
Example~\ref{ex:running-tracking} with $f=0$ and $r=2$. Then
$\theta_r=\Lambda_0=2$ and every multiple of $e$ is an equilibrium
mean. Since $\Lambda_0>\gamma$, the equilibrium with zero mean
has radius one. At zero tolerance, every nonzero multiple of $e$,
however small, gives an equilibrium with radius zero.

More generally, for centered data at resonance, replacing an
equilibrium mean $m^*$ by $am^*$ and a displacement $M$ by $aM$
in \eqref{eq:impact-at-mean} multiplies the cost change by $a^2$.
Since $M\mapsto aM$ is a bijection on $\mathcal H$ for $a\ne0$,
the radius for $am^*$ at tolerance $\delta$ equals the radius
for $m^*$ at tolerance $\delta/a^2$.

In \trackingcase{equal}, if $Q_t\succeq0$ for all $t$, then
$\Lambda_0>\gamma$ and the radius is one. Under our weaker
assumption $\overline Q_t=Q_t+\gamma C_t\succeq0$, the radius
can lie strictly between zero and one even when the MFNE is unique.

\begin{example}[A unique equilibrium with radius strictly between zero and one]
\label{ex:scalar-tracking-phase}
Take $r=1$, $d=p=1$, $A=H=0$, $D=C=1$, and a constant
state cost coefficient $Q$ with $Q+\gamma\geq0$.
The eigenvalue equation is
$-y''+(Q+\gamma)y=\Lambda y$ with $y(0)=y'(T)=0$. Thus
\begin{equation}
 \Lambda_n=Q+\gamma+\frac{(2n+1)^2\pi^2}{4T^2},
 \qquad n=0,1,\ldots.
 \label{eq:scalar-spectrum}
\end{equation}
Uniqueness holds whenever $\gamma$ differs from every eigenvalue.
By \eqref{eq:matched-tracking-radius}, whenever an MFNE exists,
its radius is one if $Q\geq-\pi^2/(4T^2)$ and equals
$1-\sqrt{1-\Lambda_0/\gamma}$ if
$-\gamma\leq Q<-\pi^2/(4T^2)$.

Take $T=\pi/2$, $\gamma=2$, and $Q=-3/2$. Although $Q<0$,
the state cost with a fixed target has quadratic coefficient
$Q+\gamma=1/2$. Together with the strictly convex control cost,
this ensures strict convexity of the individual problem.
Moreover, $\Lambda_0=3/2<\theta_r=2<19/2=\Lambda_1$, so the
MFNE is unique. A coalition of mass $s$ can block precisely when
\[
 \lambda_s=2(2s-s^2)>\tfrac32,
 \qquad\text{or equivalently}\qquad s>\tfrac12.
\]
At $s=1/2$ a displacement along the lowest eigenfunction leaves
each member's cost unchanged. For every $s>1/2$, scaling the same
displacement gives each member an arbitrarily large gain.
The radius is therefore $1/2$ at every finite tolerance.
\end{example}

\subsubsection{Coalition gains and profitable changes in the mean}
\label{subsec:continuum-gain-tolerance}
\label{subsec:continuum-mean-impact}

In \trackingcase{different}, the zero-tolerance radius alone gives
no information on the size of the gain that a small coalition can
obtain. We use the expansion of $G(s)$ near zero to determine the
mass needed to exceed a given tolerance. We then study the effect
of a profitable deviation on the population mean.

\paragraph{Coalition mass needed for a given gain.}
By Proposition~\ref{prop:continuum-gain-by-mass},
$G(s)=G_*s^2+O(s^3)$ with $G_*>0$ in \trackingcase{different}.
This suggests that the threshold for blocking at a small tolerance
$\delta$ is of order $\sqrt{\delta}$. In the following theorem we
identify this threshold and show that a coalition whose mass is
exactly equal to the threshold cannot block.

\begin{theorem}[The robustness radius at a small gain tolerance]
\label{thm:continuum-tolerance-radius}
Assume \textup{(\ref{ass:A1})}--\textup{(\ref{ass:A3})} and fix an MFNE
$(\boldsymbol\alpha^*,m^*)$ in \trackingcase{different}.
Let $G_*>0$ be the coefficient in
\eqref{eq:continuum-small-coalition-gain}. For every sufficiently
small $\delta>0$, let $s_\delta$ be the smallest positive solution
of $G(s)=\delta$. Under all three blocking conventions, no coalition
of mass at most $s_\delta$ can block, whereas coalitions of mass just
above $s_\delta$ can give every member a gain strictly greater than
$\delta$. In particular,
\begin{equation}
 \cR_{\mathsf X}^{\delta}(\boldsymbol\alpha^*)
 =s_\delta
 =\sqrt{\delta/G_*}+O(\delta),
 \qquad \delta\downarrow0,
 \quad \mathsf X\in\{\mathrm A,\mathrm P,\mathrm{TU}\}.
 \label{eq:continuum-tolerance-radius}
\end{equation}
\end{theorem}

\begin{trackingcontinuation}[continued, first blocking mass]
For $0<\delta<4$, the first solution of $G(s)=\delta$ lies on
the increasing branch, where $1/(3s)-1/2>0$. Solving for $s$ and
using the strict blocking test gives, for each convention,
\[
 \cR_{\mathsf X}^{\delta}(\boldsymbol\alpha^*)=
 \begin{cases}
 \dfrac{2\sqrt{\delta}}{3(\sqrt{\delta}+\sqrt{4-\delta})},
       &0\leq\delta<4,\\[5pt]
 1,    &\delta\geq4.
 \end{cases}
\]
As $\delta\downarrow0$, the radius is asymptotic to
$\sqrt{\delta}/3$, in agreement with \eqref{eq:continuum-tolerance-radius}.
As $\delta\uparrow4$, the radius tends to $2/3$. At $\delta=4$
it jumps to one because even the most profitable coalition can
only match the tolerance.
\end{trackingcontinuation}

The jump in Example~\ref{ex:running-tracking} occurs because the
maximal gain per member peaks at an interior coalition mass.
The next proposition gives conditions under which the radius varies
continuously with the tolerance.

\begin{proposition}[Continuity of the robustness radius]
\label{prop:continuum-radius-continuity}
Under the assumptions of Theorem~\ref{thm:lq-radius}, fix an MFNE
$(\boldsymbol\alpha^*,m^*)$ and write
$R^\delta:=\cR_{\mathsf X}^{\delta}(\boldsymbol\alpha^*)$ for the
common radius. The map $\delta\mapsto R^\delta$ is nondecreasing
and right-continuous on $[0,\infty)$, with at most countably many
discontinuities. In \trackingcase{none} and \trackingcase{equal},
it is constant. In \trackingcase{different}, it is continuous if
$0<r<1$ or if $r>1$ and $\theta_r<\Lambda_0$.
\end{proposition}

The spectrum and the equilibrium mean alone do not determine
whether the radius is continuous in the tolerance. We illustrate
this point by changing two coefficients in
Example~\ref{ex:running-tracking}.

\begin{example}[A continuous radius with the same spectrum and equilibrium mean]
\label{ex:continuum-gain-by-mass}
In Example~\ref{ex:running-tracking}, replace $r=3$ and $f=-e$
by $r=1/2$ and $f=3e/2$. Neither change affects the eigenvalue
problem. In both games $f=(2-r)e$, so
\[
 (\mathfrak a-r\mathfrak b)(e,z)
 =(2-r)\mathfrak b(e,z)=\mathfrak b(f,z),
 \qquad z\in\mathcal H.
\]
Thus $m^*=e$ solves \eqref{eq:riccati-mfg-weak-equation} in both
games. The solution is unique since $\theta_r=r$ is outside the
spectrum in each case. Both equilibria have radius zero at zero
tolerance.

To compare the gains, put $p_r(s)=2-\lambda_s=1+(1-rs)^2$.
Since only the lowest eigenfunction contributes to
\eqref{eq:continuum-gain-by-mass}, we have
\[
 G(s)=\frac{c_r^2s^2}{2p_r(s)},\qquad
 \frac{\dd}{\dd s}\left(\frac{s^2}{p_r(s)}\right)
 =\frac{2s(2-rs)}{p_r(s)^2}.
\]
For $r=3$ the gain peaks at $s=2/3$. Once the tolerance reaches
this peak, all larger masses are protected as well, and the radius
jumps from its left limit of $2/3$ to one. For $r=1/2$ the gain
is strictly increasing up to $s=1$, with
\[
 G(s)=\frac{s^2}{32(2-s+s^2/4)},\qquad
 G(1/2)=\frac1{200},\qquad G(1)=\frac1{40}.
\]
For $0<\delta<1/40$ the radius is the unique solution of
$G(s)=\delta$. In particular, at $\delta=1/200$ a coalition of
mass $1/2$ can only match the tolerance, and every larger
coalition can exceed it. The radius increases continuously to
one as $\delta\uparrow1/40$ and remains one thereafter.
Here $G_*=1/64$, so the radius is $8\sqrt{\delta}+O(\delta)$
as $\delta\downarrow0$.
\end{example}

\paragraph{How far a profitable coalition can move the mean.}
A deviation maximizing the gain need not be the one that moves
the mean the farthest. We therefore fix the tolerance and maximize
the size of the displacement over all deviations that block the
equilibrium. For a coalition $S$ of mass $s>0$ and a blocking
criterion $\mathsf X$, set
\[
 d_{S,\mathsf X}^{\delta}
 :=\sup\Bigl\{
   \|m^{S,\boldsymbol\beta}-m^*\|_C:
   \boldsymbol\beta \text{ is an $\mathsf X$-block by $S$
   at tolerance $\delta$}
 \Bigr\}.
\]

By Proposition~\ref{prop:prescribed-mean-impact}, a displacement
$M$ can be induced by a block at tolerance $\delta$ if and only
if $F_s(M)<-\delta$. Thus, although the criteria may differ as to
whether a given deviation is profitable, the set of displacements
that can be achieved is the same for all three. Since this set
depends on $S$ only through its mass, we write
\[
 d^\delta(s)
 :=d_{S,\mathsf X}^{\delta}
 =\sup\{\|M\|_C:M\in\mathcal H,\ F_s(M)<-\delta\}.
\]
Here the coalition mass is exactly $s$. If instead we allow any
coalition of mass at most $\kappa$, the corresponding bound is
\[
 D^\delta(\kappa):=\sup_{0<s\leq\kappa}d^\delta(s).
\]
We take empty suprema to be zero and write $d=d^0$ and $D=D^0$ when
every strict gain counts.
\begin{theorem}[Profitable mean displacement]
\label{thm:continuum-mean-impact}
Assume \textup{(\ref{ass:A1})}--\textup{(\ref{ass:A3})} and fix an MFNE
$(\boldsymbol\alpha^*,m^*)$. For every finite $\delta\geq0$,
the following statements hold.
\begin{enumerate}[label=\textup{(\roman*)}]
 \item In \trackingcase{none}, $D^\delta(\kappa)=0$ for
       every $\kappa\in[0,1]$.

 \item In \trackingcase{equal}, $D^\delta(\kappa)=0$ for
       $\kappa\leq\cR_r^*$ and $D^\delta(\kappa)=+\infty$ for
       $\kappa>\cR_r^*$.

 \item In \trackingcase{different}, for each fixed $\delta>0$,
       $D^\delta(\kappa)=0$ for all sufficiently small $\kappa$.
       At $\delta=0$, let
       $\mathcal U:=\{z\in\mathcal H:\|z\|_C=1\}$. Then
       \begin{equation}
        D(\kappa)=K_*\kappa^2+O(\kappa^3),
        \qquad \kappa\downarrow0,
        \qquad
        K_*:=2|c_r|\sup_{z\in\mathcal U}
        \frac{|\mathfrak b(m^*,z)|}{\mathfrak a(z,z)}
        \in(0,\infty).
        \label{eq:impact-constant}
       \end{equation}
\end{enumerate}
For the exact expression at a given mass and tolerance, see
\eqref{eq:impact-ray-delta} and the cases following it in the proof.
\end{theorem}

In particular, in \trackingcase{different}, a coalition of
arbitrarily small mass can profit at zero tolerance, but its
influence on the population mean is limited. For a coalition of
mass $s$, the maximal average gain and the supremum of the
profitable displacements are both of order $s^2$. Their respective
leading coefficients are $G_*$ and $K_*$.

A displacement can be large over a short time interval and still
have a small weighted $L^2$ norm. We show that profitability
also bounds the displacement at every point in time. Write
$\|M\|_\infty:=\sup_{0\leq t\leq T}|M_t|$. In \trackingcase{different},
every block at zero tolerance satisfies
$\|M\|_C\leq D(s)=O(s^2)$ by Theorem~\ref{thm:continuum-mean-impact}.
Since $F_s(M)<0$, \eqref{eq:impact-at-mean} and the
Cauchy--Schwarz inequality give
\[
 \mathfrak a(M,M)
 <\lambda_s\|M\|_C^2+2s^2|c_r|\|m^*\|_C\|M\|_C
 =O(s^4).
\]
As $M_0=0$, we have $\|M\|_\infty\leq\sqrt T\,\|\dot M\|_{L^2}$.
The coercivity of $\mathfrak a$ in
Lemma~\ref{lem:generalized-spectrum} therefore yields
$\|M\|_\infty=O(s^2)$.

To see that this order is sharp even for deviations confined to
an open interval $J\subset(0,T)$ on which $m^*$ is not identically
zero, choose a nonnegative $\varphi\in C_c^\infty(J)$ such that
$\varphi m^*\not\equiv0$. Set
$z=-\operatorname{sgn}(c_r)\varphi m^*$. Then $z\in\mathcal H$
and $c_r\mathfrak b(m^*,z)<0$ since $C_t\succ0$. For $M=as^2z$,
\eqref{eq:impact-at-mean} gives
\[
 \frac{F_s(as^2z)}{s^2}
 =a c_r\mathfrak b(m^*,z)
  +\frac{a^2}{2}\bigl(\mathfrak a(z,z)-\lambda_s\|z\|_C^2\bigr).
\]
The linear coefficient in $a$ is strictly negative and the
quadratic coefficient stays bounded as $s\downarrow0$. Thus we
can fix $a>0$ small enough to make this expression negative for
all sufficiently small $s$. By Proposition~\ref{prop:prescribed-mean-impact},
the common control increment $as u^z$ shifts each member's
state by $as z$ and changes her cost by $F_s(as^2z)<0$.
Since $z$ has compact support in $J$,
\eqref{eq:reachable-mean-control} gives $u^z=0$ a.e.\ outside $J$.
The resulting displacement $M=as^2z$ gives both lower bounds
below with $k_J=a\min\{\|z\|_C,\|z\|_\infty\}>0$.

\begin{corollary}[Uniform displacement bounds and localized deviations]
\label{cor:uniform-localized-displacement}
Under the assumptions of Theorem~\ref{thm:continuum-mean-impact},
suppose that \trackingcase{different} holds and $\delta=0$.
There exists $K<\infty$ such that every block by a coalition
of sufficiently small mass $s>0$ induces a mean displacement $M$
satisfying
\[
 \|M\|_C\leq Ks^2,\qquad \|M\|_\infty\leq Ks^2.
\]
Fix an open interval $J\subset(0,T)$ on which $m^*$ is not
identically zero. There exists $k_J>0$ such that every coalition
of sufficiently small mass $s>0$ can strictly lower each member's
cost while leaving controls and state paths unchanged outside $J$
and simultaneously achieving
\[
 \|M\|_C\geq k_Js^2,\qquad \|M\|_\infty\geq k_Js^2.
\]
\end{corollary}

\begin{remark}[Sensitivity to coalition mass]
\label{rem:displacement-mass-lipschitz}
At zero tolerance, a small change in coalition mass has a
limited effect on $d(s)$ as long as $\lambda_s$ stays uniformly
below $\Lambda_0$. More precisely, set
$d(0)=0$ and fix $\kappa\in(0,1]$ such that
$\eta:=\Lambda_0-\max_{0\leq s\leq\kappa}\lambda_s>0$.
Then $d$ is Lipschitz continuous on $[0,\kappa]$.

Indeed, in \trackingcase{different}, by \eqref{eq:impact-ray},
$d(s)$ is the supremum over $z\in\mathcal U$ of
\[
 \frac{2s^2|c_r\mathfrak b(m^*,z)|}{\mathfrak a(z,z)-\lambda_s}.
\]
The denominator is at least $\eta$, and
$|\mathfrak b(m^*,z)|\leq\|m^*\|_C$. Differentiating with respect
to $s$ therefore gives the common derivative bound
\[
 2|c_r|\|m^*\|_C
 \left(\frac{2\kappa}{\eta}
 +\frac{\kappa^2}{\eta^2}\max_{0\leq s\leq\kappa}|\lambda'_s|\right).
\]
The same constant is a Lipschitz bound for the supremum.
In the other two cases, the linear term in
\eqref{eq:impact-at-mean} vanishes and $d$ is identically zero
on this interval.
\end{remark}

\begin{trackingcontinuation}[continued, gain and displacement]
We compare the displacement that maximizes the gain with the
largest displacement consistent with a strict gain. The same
calculation applies to Example~\ref{ex:continuum-gain-by-mass}.
In both games $m^*=e$, $\|e\|_C=1$, and $\Lambda_0=2$. For a
prescribed displacement size $t=\|M\|_C$, Cauchy--Schwarz gives
$|\mathfrak b(e,M)|\leq t$ and the variational characterization
of $\Lambda_0$ gives $\mathfrak a(M,M)\geq2t^2$. Both bounds
are attained by $M=-\operatorname{sgn}(c_r)te$. Thus
\[
 \min_{\|M\|_C=t}F_s(M)
 =\frac{p_r(s)}{2s^2}t^2-|c_r|t,\qquad
 t_*=\frac{|c_r|s^2}{p_r(s)}.
\]
The gain is maximized at $t=t_*$. The optimal displacement is
$-t_*e$ for $r=3$ and $t_*e$ for $r=1/2$, since the target
lies above the mean in the first game and below it in the second.
The minimum cost change is strictly negative precisely for
$0<t<2t_*$. Hence $d(s)=2t_*$ is a supremum. A coalition can
move the mean almost twice as far as it does when maximizing its
gain, but at twice that distance the best possible gain is zero.

For $r=3$, the ratio $s^2/p_3(s)$ is largest at $s=2/3$.
At this mass the gain of $4$ is attained at $t_*=4/3$, and
$D(1)=d(2/3)=8/3>d(1)=12/5$. In fact, at every fixed $t>0$,
the smallest cost change over all masses is $9t^2/4-6t$.
Solving $9t^2/4-6t<-\delta$ gives
\[
 D^\delta(1)=
 \begin{cases}
  \dfrac43\bigl(1+\sqrt{1-\delta/4}\bigr),&0\leq\delta<4,\\[3pt]
  0,&\delta\geq4.
 \end{cases}
\]
As $\delta\uparrow4$, the supremum tends to $4/3$. At $\delta=4$
it drops to zero, exactly when the radius jumps to one.

For $r=1/2$, the ratio $s^2/p_r(s)$ is increasing, so the largest
allowed coalition gives the largest displacement bound. In this case
\[
 D(\kappa)=d(\kappa)
 =\frac{\kappa^2}{4-2\kappa+\kappa^2/2}
 =\tfrac14\kappa^2+O(\kappa^3).
\]
For $r=3$ and $\kappa\leq2/3$ we likewise have
$D(\kappa)=12\kappa^2/p_3(\kappa)=6\kappa^2+O(\kappa^3)$.
Thus, although arbitrarily small coalitions can profit in
both games, the leading coefficient $K_*$ of their maximal
displacement is $24$ times as large for $r=3$ as for $r=1/2$.
\end{trackingcontinuation}

\section{Proofs for the spectrum and equilibrium means}
\label{sec:proof-equilibrium}

In this section we prove the results of
Subsection~\ref{subsec:private-energy-spectrum} of Section~\ref{sec:mfne}.
In Subsection~\ref{subsec:proof-spectrum} we construct the generalized
eigenfunctions and give a variational characterization of $\Lambda_0$.
In Subsection~\ref{subsec:proof-response} we solve the representative
player's control problem and use the eigenfunctions to characterize
all the equilibrium means. Finally, in
Subsection~\ref{subsec:proof-forward} we show that the Riccati
equation associated with the mean has a bounded solution on $[0,T]$
if and only if $\theta_r<\Lambda_0$. In this case we obtain the
equilibrium mean by solving a forward ODE.

\subsection{The generalized eigenvalue problem}
\label{subsec:proof-spectrum}

\begin{proof}[Proof of Lemma~\ref{lem:generalized-spectrum}]
The idea is to use $\mathfrak a$ as the inner product on
$\mathcal H$ and to represent $\mathfrak b$ by an operator
$\mathcal K$ on this space. We first show that the norm induced by
$\mathfrak a$ is equivalent to the $H^1$ norm. We then construct
$\mathcal K$ and use the compact embedding of $H^1$ into $L^2$ to
prove its compactness. Finally, we apply the spectral theorem and
identify $\Lambda_0$ as the reciprocal of the largest eigenvalue
of $\mathcal K$.

\medskip
\noindent\emph{Step 1. Equivalence of the norms.}
Fix $y\in\mathcal H$. In this step only, we use $f$ to denote
$\dot y-Ay$. Recalling that $y_0=0$, we have
\[
 y_t=\int_0^t\Phi(t,s)f_s\dd s,
\]
where $\Phi$ is the fundamental matrix associated with $A$.
By \textup{(\ref{ass:A1})}, $\Phi$ is bounded on
$\{(t,s):0\leq s\leq t\leq T\}$. Applying the Cauchy--Schwarz
inequality and using $\dot y=Ay+f$, we obtain
\begin{equation}
 \|y\|_{H^1(0,T)}
 \leq c\|f\|_{L^2(0,T)}
 \qquad\text{for every }y\in\mathcal H,
 \label{eq:a-coercivity-estimate}
\end{equation}
where $c$ depends only on $A$ and $T$.

By \textup{(\ref{ass:A1})} and \textup{(\ref{ass:A2})}, the matrices
$B_t$ and $R_t^{-1}$ are uniformly bounded, and so is
$D_t=B_tR_t^{-1}B_t^{\mathsf T}$. Together with
\textup{(\ref{ass:A3})}, this implies that $D_t^{-1}$ is uniformly
bounded and uniformly positive definite. Since $\overline Q_t$
and $H$ are nonnegative definite, it follows from
\eqref{eq:a-coercivity-estimate} that for some $c_a>0$,
\begin{equation}
 \mathfrak a(y,y)
 \geq c_a\|y\|_{H^1(0,T)}^2
 \qquad\text{for every }y\in\mathcal H.
 \label{eq:a-coercivity}
\end{equation}

To obtain the reverse inequality, we first estimate the terminal
cost. Since $y_0=0$, we have
\begin{equation}
 |y_T|^2
 =\left|\int_0^T\dot y_t\dd t\right|^2
 \leq T\int_0^T|\dot y_t|^2\dd t
 \leq T\|y\|_{H^1(0,T)}^2.
 \label{eq:terminal-trace}
\end{equation}
Consequently,
\[
 y_T^{\mathsf T}Hy_T
 \leq T\|H\|_{\mathrm{op}}\|y\|_{H^1(0,T)}^2.
\]
Using the boundedness of $A$, $D^{-1}$, and $\overline Q$ to
estimate the integral in \eqref{eq:a-form}, we obtain
\[
 \mathfrak a(y,y)
 \leq C_a\|y\|_{H^1(0,T)}^2
\]
for some $C_a<\infty$. Thus $\mathfrak a$ is an inner product
on $\mathcal H$ and the induced norm,
\[
 \|y\|_{\mathfrak a}:=\mathfrak a(y,y)^{1/2},
\]
is equivalent to the $H^1$ norm. Since the map $y\mapsto y_0$ is
continuous on $H^1(0,T;\R^d)$, $\mathcal H$ is a closed subspace
of $H^1(0,T;\R^d)$. Hence $(\mathcal H,\mathfrak a)$ is a Hilbert
space.

\medskip
\noindent\emph{Step 2. Construction of $\mathcal K$.}
By \textup{(\ref{ass:A2})},
\[
 \mathfrak b(y,y)\geq c_0\|y\|_{L^2(0,T)}^2>0
 \qquad\text{for every }y\neq0.
\]
Moreover, by the Cauchy--Schwarz inequality and Step~1,
\begin{equation}
 |\mathfrak b(y,z)|
 \leq\|C\|_{L^\infty}\|y\|_{L^2}\|z\|_{L^2}
 \leq c\|y\|_{\mathfrak a}\|z\|_{\mathfrak a}.
 \label{eq:b-continuity}
\end{equation}
Hence, for each $y\in\mathcal H$, the linear functional
$L_y(z):=\mathfrak b(y,z)$ is continuous on
$(\mathcal H,\mathfrak a)$. By the Riesz representation theorem,
there exists a unique $\mathcal Ky\in\mathcal H$ such that
\begin{equation}
 \mathfrak a(\mathcal Ky,z)=\mathfrak b(y,z)
 \qquad\text{for every }z\in\mathcal H.
 \label{eq:compact-operator-K}
\end{equation}
By the bilinearity of $\mathfrak b$ and the uniqueness of the
representative, $\mathcal K$ is linear. Also, by
\eqref{eq:b-continuity},
\begin{align*}
 \|\mathcal Ky\|_{\mathfrak a}
 &=\sup_{\|z\|_{\mathfrak a}=1}
   |\mathfrak a(\mathcal Ky,z)|=\sup_{\|z\|_{\mathfrak a}=1}
   |\mathfrak b(y,z)|
 \leq c\|y\|_{\mathfrak a}.
\end{align*}
This proves the boundedness of $\mathcal K$.

\medskip
\noindent\emph{Step 3. Self-adjointness and positivity.}
By \eqref{eq:compact-operator-K} and the symmetry of the two forms,
\[
 \mathfrak a(\mathcal Ky,z)
 =\mathfrak b(y,z)
 =\mathfrak b(z,y)
 =\mathfrak a(\mathcal Kz,y)
 =\mathfrak a(y,\mathcal Kz).
\]
It follows that $\mathcal K$ is self-adjoint. Moreover, by Step~2,
\[
 \mathfrak a(\mathcal Ky,y)=\mathfrak b(y,y)>0
 \qquad\text{for every }y\neq0.
\]
In particular, $\mathcal K$ is positive and its kernel is trivial.

\medskip
\noindent\emph{Step 4. Compactness of the embedding of $H^1$ into $L^2$.}
We give the argument for completeness. Let $(u_j)$ be a bounded
sequence in $H^1(0,T;\R^d)$ and choose $M>0$ such that
\begin{equation}
 \sup_j\|u_j\|_{H^1(0,T)}\leq M.
 \label{eq:H1-sequence-bound}
\end{equation}

Using the absolutely continuous representatives of the $u_j$,
we obtain, for $0\leq s<t\leq T$,
\begin{align}
 |u_j(t)-u_j(s)|
 =\left|\int_s^t\dot u_j(r)\dd r\right| \leq |t-s|^{1/2}\|\dot u_j\|_{L^2(0,T)}
 \leq M|t-s|^{1/2}.
 \label{eq:H1-uniform-equicontinuity}
\end{align}
Thus $(u_j)$ is equicontinuous. We next show that
\[
 \sup_j\sup_{t\in[0,T]}|u_j(t)|<\infty.
\]
To this end, set
\[
 \bar u_j:=\frac1T\int_0^T u_j(s)\dd s.
\]
By the Cauchy--Schwarz inequality,
\[
 |\bar u_j|
 \leq T^{-1/2}\|u_j\|_{L^2(0,T)}\leq T^{-1/2}M.
\]
On the other hand, by \eqref{eq:H1-uniform-equicontinuity},
for every $t\in[0,T]$,
\begin{align*}
 |u_j(t)-\bar u_j|
 &\leq\frac1T\int_0^T|u_j(t)-u_j(s)|\dd s \leq\sqrt T\,\|\dot u_j\|_{L^2(0,T)}\leq\sqrt T M.
\end{align*}
Consequently,
\begin{equation}
 \sup_{t\in[0,T]}|u_j(t)|
 \leq (T^{-1/2}+\sqrt T)M.
 \label{eq:H1-uniform-bound}
\end{equation}

By \eqref{eq:H1-uniform-equicontinuity},
\eqref{eq:H1-uniform-bound}, and the Arzel\`a--Ascoli theorem,
there exists a subsequence $(u_{j_k})$ converging uniformly on
$[0,T]$ to some $u\in C([0,T];\R^d)$. In particular,
\[
 \|u_{j_k}-u\|_{L^2(0,T)}^2
 \leq T\|u_{j_k}-u\|_\infty^2
 \longrightarrow0.
\]
This proves the desired compactness.

\medskip
\noindent\emph{Step 5. Compactness of $\mathcal K$.}
Let $(y_j)$ be a bounded sequence in $(\mathcal H,\mathfrak a)$.
By Steps~1 and~4, along a subsequence, which we still denote by
$(y_j)$, we have
\[
 \|y_j-y_k\|_{L^2(0,T)}\longrightarrow0
 \qquad\text{as }j,k\longrightarrow\infty.
\]

We now use the first inequality in \eqref{eq:b-continuity} to
estimate the distance between $\mathcal Ky_j$ and $\mathcal Ky_k$.
Indeed, by \eqref{eq:compact-operator-K} and Step~1,
\begin{align*}
 \|\mathcal K(y_j-y_k)\|_{\mathfrak a}
 &=\sup_{\|z\|_{\mathfrak a}=1}
   |\mathfrak a(\mathcal K(y_j-y_k),z)| \\
 &=\sup_{\|z\|_{\mathfrak a}=1}
   |\mathfrak b(y_j-y_k,z)| \\
 &\leq c\|y_j-y_k\|_{L^2(0,T)}.
\end{align*}
Thus $(\mathcal Ky_j)$ is a Cauchy sequence in
$(\mathcal H,\mathfrak a)$ and hence converges in this space.
This proves the compactness of $\mathcal K$.

\medskip
\noindent\emph{Step 6. The generalized eigenvalues.}
Since $\mathcal K$ is compact, self-adjoint, and positive, with
trivial kernel, the spectral theorem yields an
$\mathfrak a$-orthonormal basis $(y_n)_{n\geq0}$ of $\mathcal H$
and a sequence of eigenvalues
\[
 \varpi_0\geq\varpi_1\geq\varpi_2\geq\cdots>0,
 \qquad %
 \varpi_n\longrightarrow0,
\]
such that
\[
 \mathcal Ky_n=\varpi_ny_n,\qquad n\geq0.
\]
The sequence is infinite since $\mathcal H$ is infinite dimensional
and $\mathcal K$ is injective. Set
\[
 \Lambda_n:=\varpi_n^{-1}.
\]
Then \eqref{eq:generalized-spectrum} holds. To identify the minimum
in \eqref{eq:first-eigenvalue}, fix a nonzero $y\in\mathcal H$ and
write
\[
 y=\sum_{n\geq0}c_ny_n.
\]
Here $c_n=\mathfrak a(y,y_n)$. By Parseval's identity,
\[
 \mathfrak a(y,y)=\sum_{n\geq0}c_n^2.
\]
Using \eqref{eq:compact-operator-K} and $\mathcal Ky_n=\varpi_ny_n$,
we also obtain
\[
 \mathfrak b(y,y)
 =\mathfrak a(\mathcal Ky,y)
 =\sum_{n\geq0}\varpi_nc_n^2
 \leq\varpi_0\sum_{n\geq0}c_n^2
 =\varpi_0\mathfrak a(y,y).
\]
Equality holds if and only if $y$ belongs to the eigenspace of
$\varpi_0$. Consequently,
\[
 \max_{y\neq0}
   \frac{\mathfrak b(y,y)}{\mathfrak a(y,y)}
 =\varpi_0,
 \qquad
 \Lambda_0
 =\min_{y\neq0}
   \frac{\mathfrak a(y,y)}{\mathfrak b(y,y)}
 =\frac1{\varpi_0}>0.
\]
Taking a minimizer and normalizing it so that
$\mathfrak b(y,y)=1$ gives \eqref{eq:first-eigenvalue-normalized}.

Finally, for every $z\in\mathcal H$, we have
\[
 \mathfrak b(y_n,z)
 =\mathfrak a(\mathcal Ky_n,z)
 =\varpi_n\mathfrak a(y_n,z).
\]
Since $\Lambda_n=\varpi_n^{-1}$, this is precisely
\eqref{eq:weak-eigenproblem}.
\end{proof}

\begin{remark}[How the tracking penalty shifts the spectrum]
Recall that $\overline Q=Q+\gamma C$ in \eqref{eq:a-form}.
Consequently, the eigenvalues depend on $\gamma$, a dependence we
suppress in the notation. To make it explicit, set
\begin{equation}
 \mathfrak a_Q(y,z)
 :=\int_0^T\!\left[
  (\dot y_t-A_ty_t)^{\mathsf T}D_t^{-1}(\dot z_t-A_tz_t)
  +y_t^{\mathsf T}Q_tz_t\right]\dd t
  +y_T^{\mathsf T}Hz_T.
 \label{eq:base-Q-form}
\end{equation}
Then
\begin{equation}
 \mathfrak a=\mathfrak a_Q+\gamma\mathfrak b.
 \label{eq:positive-Q-shift}
\end{equation}

Suppose that $Q\succeq0$. By Step~1 of the preceding proof,
$\mathfrak a_Q$ is coercive. Denote the generalized eigenvalues of
$(\mathfrak a_Q,\mathfrak b)$ by $\Lambda_n^Q$, $n\geq0$. By
\eqref{eq:positive-Q-shift}, each eigenfunction associated with
$\Lambda_n^Q$ is also an eigenfunction of
$(\mathfrak a,\mathfrak b)$ with eigenvalue $\Lambda_n^Q+\gamma$.
Thus,
\begin{equation}
 \Lambda_n=\Lambda_n^Q+\gamma,
 \qquad\text{in particular}\qquad \Lambda_0>\gamma.
 \label{eq:positive-Q-spectrum-shift}
\end{equation}

If $Q$ has negative eigenvalues, \eqref{eq:positive-Q-shift} still
holds. In this case $\mathfrak a_Q$ need not be positive definite.
The form $\mathfrak a$ remains coercive, so $\Lambda_0>0$, but
$\Lambda_0$ may be smaller than, equal to, or larger than $\gamma$.
\end{remark}

\begin{remark}[Computing the lowest eigenvalue]
We give two ways of computing $\Lambda_0$. First, we derive a
boundary value problem from \eqref{eq:weak-eigenproblem}. Let $y$
be an eigenfunction with eigenvalue $\lambda$ and set
\[
 w_t:=D_t^{-1}(\dot y_t-A_ty_t).
\]
Taking $z\in C_c^\infty((0,T);\R^d)$ in
\eqref{eq:weak-eigenproblem}, we obtain, in the weak sense,
\[
 -\dot w_t-A_t^{\mathsf T}w_t+\overline Q_ty_t=\lambda C_ty_t.
\]
Since the right-hand side and the terms involving $w$ and $y$
belong to $L^2$, it follows that $w\in H^1$. Integrating by parts
in \eqref{eq:weak-eigenproblem} for an arbitrary $z\in\mathcal H$
and recalling that $z_0=0$, we obtain
$(w_T+Hy_T)^{\mathsf T}z_T=0$. Since $z_T$ is arbitrary, the pair
$(y,w)$ satisfies
\[
 \begin{aligned}
  \dot y_t &= A_ty_t+D_tw_t, & y_0&=0,\\
  -\dot w_t &= A_t^{\mathsf T}w_t-(\overline Q_t-\lambda C_t)y_t,
    & w_T&=-Hy_T.
 \end{aligned}
\]
Conversely, integrating by parts shows that any nonzero solution
of this system yields an eigenfunction. Hence $\Lambda_0$ is the
smallest $\lambda$ for which the system has a nonzero solution.

For a numerical approximation, choose linearly independent paths
$\phi_1,\ldots,\phi_k\in\mathcal H$ and define
\[
 K_{ij}=\mathfrak a(\phi_i,\phi_j),
 \qquad M_{ij}=\mathfrak b(\phi_i,\phi_j).
\]
The smallest eigenvalue of $Kv=\lambda Mv$ is the minimum of the
Rayleigh quotient over their span. It is therefore an upper bound on
$\Lambda_0$. For nested approximation spaces whose union is dense in
$\mathcal H$, these upper bounds decrease to $\Lambda_0$.

Alternatively, we may use the Riccati equation
\eqref{eq:parameter-riccati}. As we show in
Subsection~\ref{subsec:proof-forward}, this equation admits a bounded
symmetric solution on $[0,T]$ if and only if $\lambda<\Lambda_0$,
see \eqref{eq:riccati-threshold-characterization}. We refer to
Example~\ref{ex:scalar-tracking-phase} for an explicit computation
of $\Lambda_0$.
\end{remark}

\subsection{The best response and its consistency condition}
\label{subsec:proof-response}

We first solve the control problem for a given population mean.
We then derive the equation satisfied by the mean of the optimally
controlled state and impose the consistency condition.

\begin{proof}[Proof of Proposition~\ref{prop:riccati-best-response}]
We first establish the solvability of
\eqref{eq:frozen-mean-value-system} and then verify the expression
for the value function by completing the square.

\smallskip
\noindent\emph{Step 1. Solvability of the backward equations.}
By local existence and uniqueness for ODEs, \eqref{eq:riccati}
admits a unique local solution $P$ on a backward interval
ending at $T$. Since $H$ is symmetric and the transpose of a
solution satisfies the same equation and terminal condition,
$P$ is symmetric by uniqueness.

Fix $t$ in the maximal interval of existence of $P$ and
$x\in\R^d$. We obtain lower and upper bounds on
$x^{\mathsf T}P_tx$ by considering two different paths starting
from $y_t=x$. For any continuously differentiable path
$y\colon[t,T]\to\R^d$, the symmetry of $P$ and the Riccati
equation yield
\begin{align*}
 \frac{\dd}{\dd s}(y_s^{\mathsf T}P_sy_s)
 &=\dot y_s^{\mathsf T}P_sy_s
   +y_s^{\mathsf T}\dot P_sy_s
   +y_s^{\mathsf T}P_s\dot y_s\\
 &=2y_s^{\mathsf T}P_s\dot y_s
   +y_s^{\mathsf T}
   (-A_s^{\mathsf T}P_s-P_sA_s
     +P_sD_sP_s-\overline Q_s)y_s\\
 &=2y_s^{\mathsf T}P_s(\dot y_s-A_sy_s)
   +y_s^{\mathsf T}(P_sD_sP_s-\overline Q_s)y_s.
\end{align*}

First, let $y$ be the solution of
\[
 \dot y_s=(A_s-D_sP_s)y_s,\qquad y_t=x.
\]
Substituting into the preceding identity gives
\begin{align*}
 \frac{\dd}{\dd s}(y_s^{\mathsf T}P_sy_s)
 &=-2y_s^{\mathsf T}P_sD_sP_sy_s
   +y_s^{\mathsf T}(P_sD_sP_s-\overline Q_s)y_s\\
 &=-y_s^{\mathsf T}(\overline Q_s+P_sD_sP_s)y_s
 \leq0,
\end{align*}
where the inequality follows from $\overline Q_s\succeq0$
and $D_s\succeq0$. Indeed, the symmetry of $P_s$ implies that
\[
 y_s^{\mathsf T}P_sD_sP_sy_s
 =(P_sy_s)^{\mathsf T}D_s(P_sy_s)\geq0.
\]
Integrating over $[t,T]$ and using $P_T=H$, we obtain
\[
 x^{\mathsf T}P_tx
 =y_T^{\mathsf T}Hy_T
  +\int_t^T
    y_s^{\mathsf T}(\overline Q_s+P_sD_sP_s)y_s\dd s
 \geq0.
\]
Since $x$ is arbitrary, this proves that $P_t\succeq0$.

To obtain an upper bound, let instead $y$ be the solution of
\[
 \dot y_s=A_sy_s,\qquad y_t=x.
\]
In this case, the first term in the derivative identity
vanishes, and hence
\[
 \frac{\dd}{\dd s}(y_s^{\mathsf T}P_sy_s)
 =y_s^{\mathsf T}P_sD_sP_sy_s
  -y_s^{\mathsf T}\overline Q_sy_s
 \geq-y_s^{\mathsf T}\overline Q_sy_s.
\]
Integrating over $[t,T]$ gives
\[
 y_T^{\mathsf T}Hy_T-x^{\mathsf T}P_tx
 \geq-\int_t^T y_s^{\mathsf T}\overline Q_sy_s\dd s,
\]
or, equivalently,
\[
 x^{\mathsf T}P_tx
 \leq y_T^{\mathsf T}Hy_T
     +\int_t^T y_s^{\mathsf T}\overline Q_sy_s\dd s.
\]
By Gronwall's inequality and the boundedness of $A$,
\[
 |y_s|\leq e^{\|A\|_\infty(s-t)}|x|,
 \qquad t\leq s\leq T.
\]
Consequently,
\[
 x^{\mathsf T}P_tx
 \leq e^{2T\|A\|_\infty}
       \bigl(\|H\|+T\|\overline Q\|_\infty\bigr)|x|^2.
\]
Combining the lower and upper bounds, we obtain
\[
 0\preceq P_t\preceq CI_d,
\]
for a constant $C$ independent of $t$ in the maximal interval
of existence. Thus, $P$ cannot become unbounded at a finite
left endpoint of this interval. By the continuation theorem
for ODEs, the solution extends to the entire interval $[0,T]$.

Having established the solvability of the Riccati equation,
we may now solve successively for $\xi^m$ and $\chi^m$.
The equation for $\xi^m$ is a linear backward ODE with bounded
coefficients and an integrable inhomogeneous term, since
$m\in L^2(0,T;\R^d)\subset L^1(0,T;\R^d)$.
It therefore admits a unique absolutely continuous solution,
which is bounded on $[0,T]$. Substituting $P$ and $\xi^m$
into the equation for $\chi^m$, we find that all terms in
its right-hand side are integrable. In particular, the term
$m_s^{\mathsf T}C_sm_s$ is integrable by the boundedness of
$C$ and the square integrability of $m$. Integrating backward
from the prescribed terminal condition thus yields a unique
absolutely continuous solution $\chi^m$.

\smallskip
\noindent\emph{Step 2. Verification.}
Denote the right-hand side of \eqref{eq:frozen-mean-value-function}
by $v^m(t,x)$. Fix an admissible control $\alpha$ and set
$X=X^\alpha$ and $p_s=P_sX_s+\xi_s^m$. Applying It\^o's formula to
$v^m(s,X_s)$ and adding the running cost in \eqref{eq:lq-cost}
to the drift, we see that the quadratic, linear, and constant terms
in \eqref{eq:tracking-expansion} cancel by
\eqref{eq:frozen-mean-value-system}. Recalling that
$D_s=B_sR_s^{-1}B_s^{\mathsf T}$, we are left with
\[
 \frac12\alpha_s^{\mathsf T}R_s\alpha_s+p_s^{\mathsf T}B_s\alpha_s
 +\frac12p_s^{\mathsf T}D_sp_s
 =\frac12\bigl|R_s^{1/2}(\alpha_s+R_s^{-1}B_s^{\mathsf T}p_s)\bigr|^2.
\]
Since $X$ is square integrable and $P,\xi^m,\Sigma$ are bounded,
the stochastic integral with integrand $p_s^{\mathsf T}\Sigma_s$
has zero expectation. Also, $v^m(T,\cdot)$ is the terminal cost.
Integrating over $[0,T]$ and taking expectations, we obtain
\eqref{eq:frozen-mean-square-completion} with $v^m$ in place of $V^m$.

Under \eqref{eq:riccati-best-response}, the drift of the state
process is $F_sX_s^m+b_s-D_s\xi_s^m$. The resulting linear SDE
has bounded coefficients and a unique square-integrable adapted
solution. Thus the control in \eqref{eq:riccati-best-response}
is admissible. It is the unique control for which the square
vanishes and hence the unique best response. Repeating the argument
on $[t,T]$ with $X_t=x$ yields $V^m(t,x)=v^m(t,x)$. Finally, taking
expectations in the closed-loop state equation gives
\eqref{eq:riccati-best-response-mean}.
\end{proof}

\begin{proof}[Proof of Proposition~\ref{prop:lq-mfe}]
We first obtain a deterministic control problem for the mean of
the representative player's state. Its first-order condition yields
the equation for the mean of the best response. We then impose
consistency, solve the resulting equation in the eigenbasis of
Lemma~\ref{lem:generalized-spectrum}, and identify the equilibrium
control associated with each solution.

\smallskip
\noindent\emph{Step 1. The mean of the best response, part~(i).}
Fix a deterministic population mean $m$. Given an admissible
control $\alpha$ and its state process $X$, set
\[
 \mu_t=\E[X_t],\qquad \bar u_t=\E[\alpha_t],\qquad
 Z_t=X_t-\mu_t,\qquad \widetilde\alpha_t=\alpha_t-\bar u_t.
\]
Taking expectations in \eqref{eq:lq-state}, we obtain
\[
 \dot\mu_t=A_t\mu_t+B_t\bar u_t+b_t,\qquad \mu_0=\bar x_0.
\]
Subtracting the last equation from \eqref{eq:lq-state} yields
\[
 \dd Z_t=(A_tZ_t+B_t\widetilde\alpha_t)\dd t+\Sigma_t\dd W_t.
\]
In particular, $\bar u$ determines $\mu$, and
$\widetilde\alpha$ determines $Z$. Conversely, we may combine any
deterministic square-integrable control $\bar u$ with any admissible
centered control $\widetilde\alpha$. Since the mixed terms in the
expected cost vanish, we may minimize separately over $\bar u$ and
$\widetilde\alpha$.

For a prescribed mean path $\mu\in\mathcal H_{\bar x_0}$, the
constraint on $\bar u$ is
\[
 B_t\bar u_t=w_t^\mu,\qquad
 w_t^\mu:=\dot\mu_t-A_t\mu_t-b_t.
\]
By \textup{(\ref{ass:A3})} and \eqref{eq:least-control-energy},
the unique minimizer of the control cost subject to this constraint
is $\bar u_t^\mu=R_t^{-1}B_t^{\mathsf T}D_t^{-1}w_t^\mu$.
Thus the cost associated with the mean is given by
\begin{align}
 \Phi_m(\mu)
 := {}&\int_0^T\bigg[
 \frac12(w_t^\mu)^{\mathsf T}D_t^{-1}w_t^\mu
 +\frac12\mu_t^{\mathsf T}Q_t\mu_t-f_t^{\mathsf T}\mu_t
 +\frac{\gamma}{2}(\mu_t-rm_t)^{\mathsf T}C_t(\mu_t-rm_t)
 \bigg]\dd t \notag\\
 &+\frac12\mu_T^{\mathsf T}H\mu_T-h^{\mathsf T}\mu_T.
 \label{eq:reduced-mean-objective}
\end{align}

Recall that $q$ is the mean path under the zero control. Writing
$\mu=q+y$, we have $w^q=0$ and $w^{q+y}=\dot y-Ay$. Keeping the
population mean $m$ fixed and using \eqref{eq:affine-source-zero},
we obtain
\[
 \Phi_m(q+y)-\Phi_m(q)
 =\frac12\mathfrak a(y,y)-\mathcal L_0(y)
  -\theta_r\mathfrak b(m,y),
 \qquad y\in\mathcal H.
\]

Let $\mu^m$ be the mean of the optimally controlled state in
Proposition~\ref{prop:riccati-best-response} and set $y^m=\mu^m-q$.
For $z\in\mathcal H$ and $\varepsilon\in\R$, we apply the last
identity at $y^m+\varepsilon z$ and at $y^m$ to obtain
\[
 \Phi_m(\mu^m+\varepsilon z)-\Phi_m(\mu^m)
 =\varepsilon\bigl[
   \mathfrak a(y^m,z)-\mathcal L_0(z)-\theta_r\mathfrak b(m,z)
  \bigr]
  +\frac{\varepsilon^2}{2}\mathfrak a(z,z).
\]
Since $\mu^m$ minimizes $\Phi_m$, the right-hand side is
nonnegative for both signs of $\varepsilon$. Hence the coefficient
of $\varepsilon$ vanishes, i.e.,
\[
 \mathfrak a(\mu^m-q,z)
 =\mathcal L_0(z)+\theta_r\mathfrak b(m,z),
 \qquad z\in\mathcal H,
\]
which proves \eqref{eq:tracking-mean-best-response}.

\smallskip
\noindent\emph{Step 2. The consistency condition, part~(ii).}
If $m=q+y$ is an equilibrium mean, then $\mu^m=m$. Substituting
this identity into \eqref{eq:tracking-mean-best-response} yields
\[
 \mathfrak a(y,z)-\theta_r\mathfrak b(y,z)
 =\mathcal L_0(z)+\theta_r\mathfrak b(q,z)
 =\mathcal L_{\theta_r}(z),\qquad z\in\mathcal H.
\]

Conversely, let $m=q+y$ satisfy this equation. Subtracting it from
\eqref{eq:tracking-mean-best-response}, we obtain
\[
 \mathfrak a(\mu^m-m,z)=0,\qquad z\in\mathcal H.
\]
Since $\mu^m$ and $m$ have the same initial condition,
$\mu^m-m\in\mathcal H$. Taking $z=\mu^m-m$ yields $\mu^m=m$ by
\eqref{eq:a-coercivity}. This proves the equivalence in part~\textup{(ii)}.

\smallskip
\noindent\emph{Step 3. Solution of the consistency equation,
parts~(iii) and~(iv).}
Let $(e_n)_{n\geq0}$ be an $\mathfrak a$-orthonormal eigenbasis
and write $y=\sum_{n\geq0}c_ne_n$. By \eqref{eq:weak-eigenproblem},
$\mathfrak b(y,e_n)=\mathfrak a(y,e_n)/\Lambda_n=c_n/\Lambda_n$.
Taking $z=e_n$ in \eqref{eq:riccati-mfg-weak-equation}, we obtain
\begin{equation}
 \left(1-\frac{\theta_r}{\Lambda_n}\right)c_n
 =\mathcal L_{\theta_r}(e_n).
 \label{eq:modal-consistency-explanation}
\end{equation}
By density of the span of the $e_n$ and continuity in $z$, it
suffices to solve \eqref{eq:modal-consistency-explanation} for
every $n$ and to verify that $(c_n)$ is square summable.

Suppose first that $\theta_r$ is not an eigenvalue. Then
\[
 c_n=\frac{\mathcal L_{\theta_r}(e_n)}{1-\theta_r/\Lambda_n}.
\]
By the continuity of $\mathcal L_{\theta_r}$ on
$(\mathcal H,\mathfrak a)$ and the Riesz representation theorem,
there exists a unique $w_{\theta_r}\in\mathcal H$ such that
\[
 \mathfrak a(w_{\theta_r},z)=\mathcal L_{\theta_r}(z)
 \qquad\text{for every }z\in\mathcal H.
\]
Applying Parseval's identity to $w_{\theta_r}$ gives
\[
 \sum_{n\geq0}|\mathcal L_{\theta_r}(e_n)|^2
 =\sum_{n\geq0}|\mathfrak a(w_{\theta_r},e_n)|^2
 =\|w_{\theta_r}\|_{\mathfrak a}^2<\infty.
\]
Since $\Lambda_n\to\infty$, the nonzero denominators
$1-\theta_r/\Lambda_n$ tend to one. Their absolute values are
therefore bounded below by some $d_*>0$. It follows that
\[
 \sum_{n\geq0}|c_n|^2
 \leq d_*^{-2}\sum_{n\geq0}|\mathcal L_{\theta_r}(e_n)|^2
 <\infty.
\]
Thus $\sum_n c_ne_n$ converges in $\mathcal H$, and hence in
$H^1$, by Step~1 of the proof of Lemma~\ref{lem:generalized-spectrum}.
This gives the unique equilibrium mean in
\eqref{eq:affine-spectral-solution}.

Now suppose that $\theta_r$ is an eigenvalue of multiplicity $k$.
For each of the $k$ indices with $\Lambda_n=\theta_r$,
\eqref{eq:modal-consistency-explanation} reduces to
\[
 0\cdot c_n=\mathcal L_{\theta_r}(e_n).
\]
Consequently, a solution exists only if
$\mathcal L_{\theta_r}$ vanishes on the span of the corresponding
$k$ eigenfunctions, i.e., on $\mathcal E_{\theta_r}$. Conversely,
if \eqref{eq:resonant-means} holds, these $k$ coefficients are
arbitrary. The remaining coefficients are uniquely determined,
and the same estimate as above gives their square summability.
Setting the $k$ free coefficients equal to zero gives a particular
equilibrium mean $m^*$. The set of all equilibrium means is then
$m^*+\mathcal E_{\theta_r}$.

\smallskip
\noindent\emph{Step 4. The equilibrium control, part~(v).}
Fix an equilibrium mean $m$. Subtracting the expectation of
\eqref{eq:riccati-best-response} from the control itself, we obtain
\[
 \alpha_t^{i,m,*}-\E[\alpha_t^{i,m,*}]
 =-R_t^{-1}B_t^{\mathsf T}P_t(X_t^{i,m,*}-m_t).
\]
By Step~1 the mean control is $\bar u^m$. Adding it to the last
display gives \eqref{eq:resonant-control}. Uniqueness follows from
Proposition~\ref{prop:riccati-best-response}.
\end{proof}

\subsection{A forward ODE for the equilibrium mean}
\label{subsec:proof-forward}

\begin{proof}[Proof of Proposition~\ref{prop:subcritical-forward-riccati}]
We first derive the Riccati equation from an affine representation
of the backward variable. To construct a solution, we study the
dependence of the forward--backward system on the terminal mean.
The key observation is that a loss of invertibility at any time
would give a nonzero displacement with Rayleigh quotient $\lambda$.
This proves existence when $\lambda<\Lambda_0$. For the converse,
we complete the square and evaluate the resulting identity at a
lowest eigenfunction. Finally, we use the solution of the Riccati
equation to obtain the forward equation for the equilibrium mean.

\smallskip
\noindent\emph{Step 1. Derivation of the Riccati equation.}
Keeping $\overline Q$ fixed, we replace $\theta_r$ by a parameter
$\lambda\in\R$ in the equations for $m$ and $\eta$. This gives
\[
 \dot m=Am+b-D\eta,\qquad
 -\dot\eta=A^{\mathsf T}\eta+(\overline Q-\lambda C)m-f,
 \qquad \eta_T=Hm_T-h.
\]
We seek a matrix $S^\lambda$ and a vector $\rho^\lambda$ such that
\[
 \eta_t=S_t^\lambda m_t+\rho_t^\lambda.
\]
To simplify the notation, we omit the superscript $\lambda$ for
the moment. Substituting $\eta=Sm+\rho$ into the forward equation
yields
\[
 \dot m=(A-DS)m+b-D\rho.
\]
Differentiating $\eta=Sm+\rho$ and using the last equation, we
obtain
\[
 -\dot\eta
 =\bigl[-\dot S-S(A-DS)\bigr]m-S(b-D\rho)-\dot\rho.
\]
On the other hand, the backward equation gives
\[
 -\dot\eta
 =\bigl[A^{\mathsf T}S+\overline Q-\lambda C\bigr]m
   +A^{\mathsf T}\rho-f.
\]
Equating the coefficients of $m$ in the last two displays yields
\[
 -\dot S=A^{\mathsf T}S+SA-SDS+\overline Q-\lambda C.
\]
The terminal condition $\eta_T=Hm_T-h$ gives $S_T=H$ and
$\rho_T=-h$. This yields \eqref{eq:parameter-riccati}. In particular,
for $\lambda=0$ we recover \eqref{eq:riccati}, so that $S^0=P$.

\smallskip
\noindent\emph{Step 2. A candidate solution.}
For the moment we leave the initial mean unspecified. Fix
$a,e\in\R^d$ and consider two solutions of the system in Step~1
with terminal values $(m_T,\eta_T)$ and
$(\widetilde m_T,\widetilde\eta_T)$ given, respectively, by
\[
 (a,Ha-h)
 \qquad\text{and}\qquad
 (a+e,H(a+e)-h).
\]
For each pair, both terminal values are prescribed. Hence the
linear system admits a unique solution backward on $[0,T]$.
Setting $u^e:=\widetilde m-m$ and $v^e:=\widetilde\eta-\eta$,
we obtain
\[
 \dot u^e=Au^e-Dv^e,\qquad
 -\dot v^e=A^{\mathsf T}v^e+(\overline Q-\lambda C)u^e,
 \qquad u_T^e=e,\quad v_T^e=He.
\]
In particular, these differences depend only on $e$ and are
linear in $e$. The representation in Step~1 would imply
$v_t^e=S_t^\lambda u_t^e$ for every $e\in\R^d$. To identify
$S_t^\lambda$, let $e_1,\ldots,e_d$ denote the standard basis
of $\R^d$ and set
\[
 U_t=[u_t^{e_1}\ \cdots\ u_t^{e_d}],
 \qquad
 V_t=[v_t^{e_1}\ \cdots\ v_t^{e_d}].
\]
Then $u_t^e=U_te$ and $v_t^e=V_te$ for every $e\in\R^d$, where
\[
 \dot U=AU-DV,\qquad
 -\dot V=A^{\mathsf T}V+(\overline Q-\lambda C)U,
 \qquad U_T=I_d,\quad V_T=H.
\]
Whenever $U_t$ is invertible, $e=U_t^{-1}u_t^e$ and hence
\[
 v_t^e=V_tU_t^{-1}u_t^e.
\]
We are thus led to consider $S_t^\lambda=V_tU_t^{-1}$.

\smallskip
\noindent\emph{Step 3. Existence on $[0,T]$ for $\lambda<\Lambda_0$.}
We first show that $U_t$ is invertible for every $t\in[0,T]$.
Otherwise, since $U_T=I_d$, there exist $t_0<T$ and $e\ne0$
such that $U_{t_0}e=0$. Thus $u_{t_0}^e=0$ and $u_T^e=e$.
We extend the restriction of $u^e$ to $[t_0,T]$ by zero and set
\[
 y_t=
 \begin{cases}
  0,     & 0\leq t<t_0,\\
  u_t^e, & t_0\leq t\leq T.
 \end{cases}
\]
Since $u_{t_0}^e=0$, the path $y$ belongs to $\mathcal H$.
Moreover, $y_T=e\ne0$. To compute its Rayleigh quotient,
observe that on $[t_0,T]$, by the equations in Step~2,
\[
 \frac{\dd}{\dd t}\bigl((u_t^e)^{\mathsf T}v_t^e\bigr)
 =-(v_t^e)^{\mathsf T}D_tv_t^e
  -(u_t^e)^{\mathsf T}(\overline Q_t-\lambda C_t)u_t^e.
\]
Also, since $\dot u^e-Au^e=-Dv^e$, we have
\[
 (\dot u^e-Au^e)^{\mathsf T}D^{-1}(\dot u^e-Au^e)
 =(v^e)^{\mathsf T}Dv^e.
\]
Recalling that $y$ vanishes on $[0,t_0]$, we obtain
\begin{align*}
 \mathfrak a(y,y)-\lambda\mathfrak b(y,y)
 &=\int_{t_0}^T\!\bigl[
      (v_t^e)^{\mathsf T}D_tv_t^e
      +(u_t^e)^{\mathsf T}(\overline Q_t-\lambda C_t)u_t^e
    \bigr]\dd t+e^{\mathsf T}He\\
 &=-\bigl[(u_t^e)^{\mathsf T}v_t^e\bigr]_{t_0}^{T}
    +e^{\mathsf T}He
 =0.
\end{align*}
In the last equality we used $u_{t_0}^e=0$, $u_T^e=e$, and
$v_T^e=He$. On the other hand, by \eqref{eq:first-eigenvalue},
\[
 \mathfrak a(y,y)-\lambda\mathfrak b(y,y)
 \geq(\Lambda_0-\lambda)\mathfrak b(y,y)>0.
\]
This contradiction proves the invertibility of $U_t$ on $[0,T]$.

It follows that $S^\lambda=VU^{-1}$ is bounded on $[0,T]$.
To verify symmetry, note that the derivative of
$U^{\mathsf T}V-V^{\mathsf T}U$ vanishes by the equations for
$U$ and $V$, and its terminal value is $H-H^{\mathsf T}=0$.
Thus $U^{\mathsf T}V=V^{\mathsf T}U$. Multiplying on the left by
$(U^{-1})^{\mathsf T}$ and on the right by $U^{-1}$ yields
$S^\lambda=(S^\lambda)^{\mathsf T}$. Finally, differentiating
$V=S^\lambda U$ gives
\[
 \dot S^\lambda=(\dot V-S^\lambda\dot U)U^{-1}.
\]
Substituting the equations for $U,V$ yields
\eqref{eq:parameter-riccati}, with $S_T^\lambda=H$.

\smallskip
\noindent\emph{Step 4. Necessity of $\lambda<\Lambda_0$.}
Suppose that \eqref{eq:parameter-riccati} admits a bounded symmetric
solution on $[0,T]$. Fix $y\in\mathcal H$. Integrating the derivative
of $y_t^{\mathsf T}S_t^\lambda y_t$ and using
\eqref{eq:parameter-riccati}, $y_0=0$, and $S_T^\lambda=H$, we
obtain, after completing the square,
\begin{equation}
 \mathfrak a(y,y)-\lambda\mathfrak b(y,y)
 =\int_0^T
 [\dot y-(A-DS^\lambda)y]^{\mathsf T}D^{-1}
 [\dot y-(A-DS^\lambda)y]\dd t.
 \label{eq:parameter-riccati-energy}
\end{equation}
We claim that the integral on the right is strictly positive for
every nonzero $y\in\mathcal H$. Indeed, if it vanishes, the positive
definiteness of $D^{-1}$ implies that $\dot y=(A-DS^\lambda)y$
a.e. Since $y_0=0$, uniqueness for this linear ODE yields $y=0$.
Taking $y$ to be a lowest eigenfunction in
\eqref{eq:parameter-riccati-energy}, we therefore obtain
$(\Lambda_0-\lambda)\mathfrak b(y,y)>0$, so that
$\lambda<\Lambda_0$. Together with Step~3, this proves
\eqref{eq:riccati-threshold-characterization}.

\smallskip
\noindent\emph{Step 5. The forward equation for the equilibrium mean.}
Let $\lambda=\theta_r<\Lambda_0$. Denote by $m$ the unique equilibrium
mean given by Proposition~\ref{prop:lq-mfe} and set
$S=S^{\theta_r}$. To verify the representation in Step~1, let
$\rho_t=\eta_t-S_tm_t$. Then
\[
 \rho_T=(Hm_T-h)-Hm_T=-h.
\]
Differentiating $\rho=\eta-Sm$ and using the coupled equations gives
\[
 -\dot\rho
 =\bigl[\dot S+A^{\mathsf T}S+SA-SDS
        +\overline Q-\theta_r C\bigr]m
   +(A-DS)^{\mathsf T}\rho+Sb-f.
\]
By \eqref{eq:parameter-riccati}, the matrix in brackets vanishes.
It follows that $\rho$ solves \eqref{eq:affine-decoupling-vector},
including the terminal condition. Uniqueness for this linear ODE
implies that $\rho=\rho^{\theta_r}$.

In particular, we can solve backward for $S^{\theta_r}$ and then
for $\rho^{\theta_r}$ without knowing $m$. Substituting
$\eta=S^{\theta_r}m+\rho^{\theta_r}$ into $\dot m=Am+b-D\eta$
yields \eqref{eq:affine-forward-mean}, which determines $m$ uniquely
from $m_0=\bar x_0$. Finally, recalling that $\eta=Pm+\xi^m$, we
obtain $\xi^m=(S^{\theta_r}-P)m+\rho^{\theta_r}$, proving
\eqref{eq:xi-decoupling}.
\end{proof}

We emphasize that $\theta_r<\Lambda_0$ characterizes the
solvability of the Riccati equation on $[0,T]$. By
Proposition~\ref{prop:lq-mfe}, the equilibrium mean is unique
even for $\theta_r>\Lambda_0$ provided that $\theta_r$ is not
an eigenvalue. If $Q\succeq0$, then
$\Lambda_0=\Lambda_0^Q+\gamma$ by \eqref{eq:positive-Q-spectrum-shift}.
Thus the forward representation is available for every $0\leq r\leq1$.
For $r>1$, it is available if and only if
$\gamma(r-1)<\Lambda_0^Q$.

\section{Proofs for continuum coalitions}
\label{sec:proof-coalitions}

In this section we prove the results of Section~\ref{sec:coalitions}.
We first prescribe a change in the population mean. In
Subsection~\ref{sssec:tracking-displacement-cost} we compute the
least average change in cost over all deviations inducing this
change in the mean. We show that a single deviation attains the
minimum for each member of the coalition. This observation allows
us to treat the three blocking criteria of
Subsection~\ref{sec:definitions} simultaneously.

In Subsection~\ref{subsec:proof-gain-radius} we optimize over the
change in the mean and obtain the maximal gain per member and the
robustness radius. In Subsection~\ref{subsec:proof-coalition-impact}
we study the dependence of the radius on the tolerance and estimate
how far a coalition can move the population mean while profiting.

\subsection{The cost of moving the population mean}
\label{sssec:tracking-displacement-cost}

We start with a lower bound on the average change in cost. The
members of the coalition may use different controls. The bound,
however, depends on their choice of controls only through the
resulting change in the population mean.

\begin{lemma}[A lower bound on the coalition's average cost change]
\label{lem:tracking-coalition-identity}
Under \textup{(\ref{ass:A1})}--\textup{(\ref{ass:A3})}, let
$(\boldsymbol\alpha^*,m^*)$ be an MFNE of the tracking game.
Fix a coalition $S$ of mass $s=\ell(S)>0$ and a deviation
$\boldsymbol\beta=(\beta^i)_{i\in S}\in\mathcal A_S$. Set
\[
 y_t^i:=\E[X_t^{i,\beta^i}]-m_t^*,
 \qquad
 M_t:=\int_S y_t^i\,\dd\ell(i).
\]
Then $y^i$ is the change in the mean state of player $i$. Since the
players outside $S$ keep their equilibrium controls, $M$ is the
change in the population mean. We have
\begin{equation}
 \overline\Delta_S
 \geq
 \frac{\Lambda_0-2\gamma rs+\gamma r^2s^2}{2s^2}
       \mathfrak b(M,M)
 +\gamma r(r-1)\mathfrak b(m^*,M).
 \label{eq:tracking-spectral-coalition-bound}
\end{equation}
\end{lemma}

\begin{proof}
We proceed in three steps. For each member we first separate the
cost of changing her control, with the target held fixed, from the
effect of moving the target. We then average over the coalition.
Finally, we bound from below the cost of producing $M$ by applying
Jensen's inequality first with respect to the private randomness
and then with respect to the members of the coalition.

\smallskip
\noindent\emph{Step 1. The change in the cost of an individual player.}
Recall that for $\ell$-almost every $i\in S$ we have
$\E[X^{i,\alpha^{i,*}}]=m^*$. For such an $i$, write
\[
 y_t^i:=\E[X_t^{i,\beta^i}]-m_t^*
\]
for the change in her mean state. In particular, the change in
the population mean is given by
\[
 M_t=\int_S y_t^i\dd\ell(i).
\]
Adding and subtracting the cost of using $\beta^i$ when the
population mean is held fixed at $m^*$, we obtain
\begin{align*}
 \Delta^i
 &=J_r^i(\beta^i;m^*+M)-J_r^i(\alpha^{i,*};m^*)\\
 &=[J_r^i(\beta^i;m^*)-J_r^i(\alpha^{i,*};m^*)]+
   [J_r^i(\beta^i;m^*+M)-J_r^i(\beta^i;m^*)].
\end{align*}
We consider the two differences separately. By
Proposition~\ref{prop:riccati-best-response}, the optimal feedback
for the given mean $m^*$ is
\[
 \widehat\alpha_t(x;m^*)
 =-R_t^{-1}B_t^{\mathsf T}(P_tx+\xi_t^{m^*}).
\]
In evaluating the first difference, we apply this feedback to the
state corresponding to $\beta^i$. To this end, put
\[
 v_t^i
 :=\beta_t^i-\widehat\alpha_t(X_t^{i,\beta^i};m^*)
 =\beta_t^i+R_t^{-1}B_t^{\mathsf T}
              (P_tX_t^{i,\beta^i}+\xi_t^{m^*}).
\]
It follows from \eqref{eq:frozen-mean-square-completion} that
\[
 J_r^i(\beta^i;m^*)-J_r^i(\alpha^{i,*};m^*)
 =\frac12 \mathcal Q^i,
 \qquad
 \mathcal Q^i:=\E\int_0^T(v_t^i)^{\mathsf T}R_tv_t^i\dd t.
\]

For the second difference, set $X_t=X_t^{i,\beta^i}$ and recall
that $|x|_{C_t}^2=x^{\mathsf T}C_tx$. Since the mean does not enter
the dynamics, the state process is the same in both costs. Thus,
\begin{align*}
 &J_r^i(\beta^i;m^*+M)-J_r^i(\beta^i;m^*)\\
 &\quad=\frac{\gamma}{2}\E\int_0^T
 \left[
   |X_t-r(m_t^*+M_t)|_{C_t}^2
   -|X_t-rm_t^*|_{C_t}^2
 \right]\dd t\\
 &\quad=-\gamma r\,\mathfrak b(\E[X]-rm^*,M)
        +\frac{\gamma r^2}{2}\mathfrak b(M,M).
\end{align*}
In the last equality we used the fact that $M$ is deterministic.
Combining the two expressions and substituting
$\E[X]-rm^*=y^i+(1-r)m^*$, we obtain
\begin{equation}
 \Delta^i
 =\frac12\mathcal Q^i
  -\gamma r\mathfrak b(y^i,M)
  +\gamma r(r-1)\mathfrak b(m^*,M)
  +\frac{\gamma r^2}{2}\mathfrak b(M,M).
 \label{eq:tracking-individual-change}
\end{equation}

\smallskip
\noindent\emph{Step 2. The average change in cost.}
Set $\mathcal Q:=\int_S\mathcal Q^i\dd\ell(i)$. By the definition
of $M$ and the bilinearity of $\mathfrak b$, we have
\[
 \int_S\mathfrak b(y^i,M)\dd\ell(i)=\mathfrak b(M,M).
\]
The last two terms on the right-hand side of
\eqref{eq:tracking-individual-change} are independent of $i$.
Integrating over $S$ and dividing by $s$ yields
\begin{equation}
 \overline\Delta_S
 =\frac{\mathcal Q}{2s}
  -\frac{\gamma r}{s}\left(1-\frac{rs}{2}\right)\mathfrak b(M,M)
  +\gamma r(r-1)\mathfrak b(m^*,M).
 \label{eq:tracking-aggregate-change}
\end{equation}

\smallskip
\noindent\emph{Step 3. A lower bound on $\mathcal Q$.}
By definition,
$\beta_t^i=\widehat\alpha_t(X_t^{i,\beta^i};m^*)+v_t^i$.
The equilibrium control is given by the same feedback evaluated
at $X_t^{i,\alpha^{i,*}}$. Subtracting the two state equations
and taking expectations, we obtain
\[
 \dot y_t^i=F_ty_t^i+B_t\E[v_t^i],\qquad
 y_0^i=0,\qquad F_t:=A_t-D_tP_t.
\]
In particular, $B_t\E[v_t^i]=\dot y_t^i-F_ty_t^i$ for a.e.\ $t$.
Hence, by Jensen's inequality and \eqref{eq:least-control-energy},
\begin{align*}
 \E[(v_t^i)^{\mathsf T}R_tv_t^i]
 &\geq (\E[v_t^i])^{\mathsf T}R_t\E[v_t^i]\geq (\dot y_t^i-F_ty_t^i)^{\mathsf T}
        D_t^{-1}(\dot y_t^i-F_ty_t^i).
\end{align*}
Recall that $P=S^0$. Taking $\lambda=0$ in
\eqref{eq:parameter-riccati-energy} and using polarization, we get
\begin{equation}
 \mathfrak a(y,z)
 =\int_0^T(\dot y_t-F_ty_t)^{\mathsf T}
           D_t^{-1}(\dot z_t-F_tz_t)\dd t,
 \qquad y,z\in\mathcal H.
 \label{eq:tracking-riccati-energy}
\end{equation}
Integrating the preceding inequality in time and using
\eqref{eq:tracking-riccati-energy} with $y=z=y^i$, we conclude that
$\mathcal Q^i\geq\mathfrak a(y^i,y^i)$.

The average change in the mean state of the members of $S$ is $M/s$.
Applying Jensen's inequality to $y\mapsto\mathfrak a(y,y)$ with
respect to the probability measure $\dd\ell(i)/s$ on $S$ gives
\begin{equation}
 \mathcal Q
 \geq\int_S\mathfrak a(y^i,y^i)\dd\ell(i)
 \geq s\,\mathfrak a(M/s,M/s)
 =\frac1s\mathfrak a(M,M).
 \label{eq:tracking-compression}
\end{equation}
By \eqref{eq:first-eigenvalue},
$\mathfrak a(M,M)\geq\Lambda_0\mathfrak b(M,M)$.
Substituting this estimate and \eqref{eq:tracking-compression}
into \eqref{eq:tracking-aggregate-change}, we obtain
\[
 \overline\Delta_S
 \geq
 \frac{\Lambda_0-2\gamma rs+\gamma r^2s^2}{2s^2}
       \mathfrak b(M,M)
 +\gamma r(r-1)\mathfrak b(m^*,M),
\]
as claimed in \eqref{eq:tracking-spectral-coalition-bound}.
\end{proof}

\begin{proof}[Proof of Proposition~\ref{prop:prescribed-mean-impact}]
Combining \eqref{eq:tracking-aggregate-change} and
\eqref{eq:tracking-compression} gives
$\overline\Delta_S\geq F_s(M)$. We show that the same deviation
attains this bound for every member of $S$.

Set $y=M/s$. Let each member add to her equilibrium control the
deterministic increment
$u_t=R_t^{-1}B_t^{\mathsf T}D_t^{-1}(\dot y_t-A_ty_t)$
from \eqref{eq:least-control-energy}. Since $u$ is square integrable,
this defines a deviation in $\mathcal A_S$. By linearity, each
member's state changes by $y$ and the population mean by $sy=M$.
Moreover, the difference between the two feedback controls evaluated
at states differing by $y_t$ is $-R_t^{-1}B_t^{\mathsf T}P_ty_t$.
It follows that
$v_t^i=u_t+R_t^{-1}B_t^{\mathsf T}P_ty_t
=R_t^{-1}B_t^{\mathsf T}D_t^{-1}(\dot y_t-F_ty_t)$.
Hence $\mathcal Q^i=\mathfrak a(y,y)$ by
\eqref{eq:tracking-riccati-energy}. Substituting in
\eqref{eq:tracking-individual-change} gives $\Delta^i=F_s(M)$.

Consequently, if $F_s(M)<-\delta$, the above deviation gives each
member a gain strictly greater than $\delta$. Conversely, under
each of the three criteria, a block must yield an average gain
strictly greater than $\delta$. The lower bound on
$\overline\Delta_S$ then implies $F_s(M)<-\delta$.
\end{proof}

\subsection{The spectral gain formula and the robustness radius}
\label{subsec:proof-gain-radius}

By Proposition~\ref{prop:prescribed-mean-impact}, it remains to
minimize $F_s$ over $\mathcal H$ for each $s$. We use the
generalized eigenfunctions to reduce this problem to a sequence of
one-dimensional minimization problems.

\begin{proof}[Proof of Proposition~\ref{prop:continuum-gain-by-mass}]
We first express $F_s$ in the generalized eigenbasis. We then
distinguish the three cases according to the sign of
$\Lambda_0-\lambda_s$. At equality, the restriction of the linear
term to the lowest eigenspace determines whether the gain is finite.
We conclude with the expansion of $G(s)$ as $s\downarrow0$.

\smallskip
\noindent\emph{Step 1. The expansion of $F_s$.}
Fix $s\in(0,1]$ and write $M=\sum_{n\geq0}x_ne_n$ in the
$\mathfrak a$-orthonormal eigenbasis. Recall that
$b_n=c_r\mathfrak b(m^*,e_n)$. The identity
\[
 \mathfrak b(e_j,e_n)
 =\frac{\mathfrak a(e_j,e_n)}{\Lambda_n}
 =\frac{\mathbf{1}_{\{j=n\}}}{\Lambda_n}
\]
shows that the eigenfunctions are also orthogonal with respect
to $\mathfrak b$. Hence, by \eqref{eq:impact-at-mean},
\[
 F_s(M)=\sum_{n\geq0}
 \left[\frac{1-\lambda_s/\Lambda_n}{2s^2}\,x_n^2+b_nx_n\right].
\]
We next show that $(b_n)_{n\geq0}$ is square summable. Although
$m^*$ need not belong to $\mathcal H$ since $m_0^*$ may be nonzero,
the map $z\mapsto c_r\mathfrak b(m^*,z)$ is a continuous linear
functional on $\mathcal H$. Indeed, by the Cauchy--Schwarz inequality
and \eqref{eq:first-eigenvalue},
\[
 |c_r\mathfrak b(m^*,z)|
 \leq |c_r|\|m^*\|_C\|z\|_C
 \leq \frac{|c_r|\|m^*\|_C}{\sqrt{\Lambda_0}}\,
       \|z\|_{\mathfrak a},
 \qquad z\in\mathcal H.
\]
By the Riesz representation theorem, there exists a unique
$w\in\mathcal H$ such that
\[
 \mathfrak a(w,z)=c_r\mathfrak b(m^*,z)
 \qquad\text{for every }z\in\mathcal H.
\]
Taking $z=e_n$, we obtain $\mathfrak a(w,e_n)=b_n$ for every
$n\geq0$. Hence $w=\sum_{n\geq0}b_ne_n$, and by Parseval's identity,
\[
 \sum_{n\geq0}b_n^2
 =\sum_{n\geq0}|\mathfrak a(w,e_n)|^2
 =\mathfrak a(w,w)<\infty.
\]

\smallskip
\noindent\emph{Step 2. The case $\lambda_s<\Lambda_0$.}
Here the coefficients $1-\lambda_s/\Lambda_n$ are bounded from
below by a strictly positive constant, uniformly in $n$.
Minimizing the $n$th summand over $x_n$, we obtain
\[
 x_n^*=-\frac{s^2b_n}{1-\lambda_s/\Lambda_n}.
\]
It follows from Step~1 and the uniform lower bound on the
denominators that $\sum_{n\geq0}(x_n^*)^2<\infty$. Thus
$M^*=\sum_{n\geq0}x_n^*e_n$ belongs to $\mathcal H$ and minimizes
$F_s$. Consequently,
\[
 G(s)=-F_s(M^*)
 =\frac{s^2}{2}\sum_{n\geq0}
   \frac{b_n^2}{1-\lambda_s/\Lambda_n},
\]
as claimed in \eqref{eq:continuum-gain-by-mass}.

\smallskip
\noindent\emph{Step 3. The case $\lambda_s>\Lambda_0$.}
Choose $n$ with $\Lambda_n=\Lambda_0$. Taking $M=t e_n$ gives
\[
 F_s(t e_n)
 =\frac{t^2}{2s^2}\left(1-\frac{\lambda_s}{\Lambda_0}\right)+t b_n.
\]
Since the coefficient of $t^2$ is negative, $F_s(t e_n)\to-\infty$
as $|t|\to\infty$. Hence $G(s)=+\infty$.

\smallskip
\noindent\emph{Step 4. The case $\lambda_s=\Lambda_0$.}
For each $n$ with $\Lambda_n=\Lambda_0$, we have $F_s(t e_n)=t b_n$.
If $b_n\ne0$ for some such $n$, taking $t$ of the opposite sign
and letting $|t|\to\infty$ gives $G(s)=+\infty$.

Assume now that $b_n=0$ for all $n$ with $\Lambda_n=\Lambda_0$.
Then $F_s$ is independent of the corresponding coordinates, which
we may set equal to zero. Denote by $\Lambda_+$ the smallest
eigenvalue strictly larger than $\Lambda_0$. We have
\[
 1-\frac{\Lambda_0}{\Lambda_n}
 \geq 1-\frac{\Lambda_0}{\Lambda_+}>0
 \qquad\text{whenever }\Lambda_n>\Lambda_0.
\]
For each of the remaining indices, the contribution to the gain is
\[
 -b_nx_n-\frac{1-\Lambda_0/\Lambda_n}{2s^2}x_n^2.
\]
The maximum of this strictly concave quadratic function of $x_n$
is $s^2b_n^2/[2(1-\Lambda_0/\Lambda_n)]$. As in Step~2, the maximizing
sequence of coordinates is square summable. Summing over $n$ gives
\[
 G(s)=\frac{s^2}{2}
 \sum_{\{n:\,\Lambda_n>\Lambda_0\}}
 \frac{b_n^2}{1-\Lambda_0/\Lambda_n}<\infty.
\]

\smallskip
\noindent\emph{Step 5. The gain for small coalitions.}
Since $\lambda_s=O(s)$ as $s\downarrow0$ and
$\Lambda_n\geq\Lambda_0>0$, for all sufficiently small $s$ we have
$\lambda_s<\Lambda_0$ and $(1-\lambda_s/\Lambda_n)^{-1}=1+O(s)$
uniformly in $n$. Substituting in \eqref{eq:continuum-gain-by-mass}
and using the square summability of $(b_n)_{n\geq0}$, we obtain
$G(s)=\tfrac12s^2\sum_n b_n^2+O(s^3)$.

By Step~1, the coefficient of $s^2$ is $\mathfrak a(w,w)/2$.
To obtain the variational representation of this coefficient,
recall the definition of $w$ and apply the Cauchy--Schwarz
inequality. For every nonzero $z\in\mathcal H$, we have
\[
 c_r^2\frac{\mathfrak b(m^*,z)^2}{\mathfrak a(z,z)}
 =\frac{\mathfrak a(w,z)^2}{\mathfrak a(z,z)}
 \leq\mathfrak a(w,w).
\]
Equality holds for $z=w$ if $w\ne0$ and for every nonzero $z$ if
$w=0$. Taking the supremum over $z$, we get
\[
 G_*=\frac12\sum_{n\geq0}b_n^2
 =\frac12\mathfrak a(w,w)
 =\frac{c_r^2}{2}\sup_{0\ne z\in\mathcal H}
   \frac{\mathfrak b(m^*,z)^2}{\mathfrak a(z,z)}.
\]
In \trackingcase{different}, $c_r\ne0$ and $m^*\not\equiv0$.
Taking $z_t=t\,m_t^*$, we have $z\in\mathcal H$ and
$\mathfrak b(m^*,z)>0$. Hence $G_*>0$. In the other two cases,
either $c_r=0$ or $m^*\equiv0$. Thus $b_n=0$ for all $n$ and
\eqref{eq:continuum-gain-by-mass} gives $G(s)=0$ for all sufficiently
small $s$.
\end{proof}

\begin{proof}[Proof of Theorem~\ref{thm:lq-radius}]
We first establish the characterization of the radius in terms of
$G$ and show that the equilibrium is robust up to and including
this radius. We then consider the three cases separately. The
distinction between \trackingcase{equal} and \trackingcase{different}
is whether the linear term in \eqref{eq:impact-at-mean} vanishes.

By Proposition~\ref{prop:prescribed-mean-impact}, a coalition of
mass $s$ can block if and only if there exists $M\in\mathcal H$
such that $F_s(M)<-\delta$, or equivalently, $G(s)>\delta$.
This proves the formula for the radius. To see that it is attained,
observe that for each fixed $M$, $s\mapsto F_s(M)$ is continuous
on $(0,1]$. Thus, if $F_s(M)<-\delta$, the same strict inequality
holds for all masses sufficiently close to $s$. In particular, if
the set of blocking masses is nonempty and its infimum is positive,
this infimum cannot be a blocking mass. If the set is empty or
its infimum is zero, the assertion follows from the definition.

\smallskip
\noindent\emph{\trackingcase{none}.}
If $r=0$, each player's equilibrium control minimizes her cost
independently of the controls of the other players. Consequently,
no coalition can block and the radius is one.

\smallskip
\noindent\emph{\trackingcase{equal}.}
Fix a coalition $S$ of mass $s>0$ and denote by $M$ the change in
the population mean induced by a deviation of $S$.
Since $(r-1)m^*\equiv0$, the linear term in
\eqref{eq:tracking-spectral-coalition-bound} vanishes. Hence,
\begin{equation}
 \overline\Delta_S
 \geq \frac{p_r(s)}{2s^2}\,\mathfrak b(M,M),
 \label{eq:tracking-positive-bound}
\end{equation}
where
\begin{equation}
 p_r(s):=\Lambda_0-2\gamma rs+\gamma r^2s^2
        =\Lambda_0-\gamma+\gamma(1-rs)^2.
 \label{eq:tracking-radius-polynomial}
\end{equation}
Recall from \eqref{eq:first-eigenvalue-normalized} that
$\Lambda_0$ is the least energy $\mathfrak a(z,z)$ over all
displacements satisfying $\mathfrak b(z,z)=1$. The bound
\eqref{eq:tracking-positive-bound} holds for arbitrary admissible
deviations, even when the controls differ across members. Thus,
if $p_r(s)\geq0$, no coalition of mass $s$ can reduce its average
cost and hence none can block under any of the three criteria.

If $\Lambda_0\geq\gamma$, then $p_r(s)\geq0$ for all $s\in(0,1]$,
and the radius is one. Suppose now that $0<\Lambda_0<\gamma$.
The roots of $p_r$ are
\[
 s_\pm=\frac{1\pm\sqrt{1-\Lambda_0/\gamma}}{r},
\]
and $p_r(s)<0$ precisely when $s\in(s_-,s_+)$.

It follows that no coalition of mass at most $\min\{1,s_-\}$ can
block. This proves the result when $s_-\geq1$.

Suppose that $s_-<1$. We show that every coalition of mass
$s\in(s_-,s_+)\cap(0,1]$ can block. Let $z$ be an eigenfunction
corresponding to $\Lambda_0$, so that
$\mathfrak a(z,z)=\Lambda_0\mathfrak b(z,z)$.
By \eqref{eq:least-control-energy}, the deterministic control
\[
 u_t^z=R_t^{-1}B_t^{\mathsf T}D_t^{-1}(\dot z_t-A_tz_t)
\]
produces the state displacement $z$. For every $i\in S$, let
$\beta_t^{i,\varepsilon}=\alpha_t^{i,*}+\varepsilon u_t^z$.
Each member's state changes by $\varepsilon z$ and the population
mean by $M=s\varepsilon z$. Thus the change in the tracking error
is $(1-rs)\varepsilon z$. In particular, the contribution of the
tracking term to the coefficient of $\varepsilon^2/2$ is
$\gamma(1-rs)^2\mathfrak b(z,z)$, whereas $\mathfrak a(z,z)$
already includes $\gamma\mathfrak b(z,z)$ for a fixed target.
By Proposition~\ref{prop:prescribed-mean-impact}, each member's cost
changes by $F_s(s\varepsilon z)$. Substituting $\lambda_s$ and
using the choice of $z$, we obtain
\begin{equation}
 \Delta^i(\varepsilon)
 =\frac{\varepsilon^2}{2}
  \left[\mathfrak a(z,z)
        -\gamma(2rs-r^2s^2)\mathfrak b(z,z)\right]
 =\frac{\varepsilon^2}{2}p_r(s)\mathfrak b(z,z).
 \label{eq:tracking-sharp-common-block}
\end{equation}
Since $p_r(s)<0$ and every finite multiple of $u^z$ is admissible,
we may choose $|\varepsilon|$ sufficiently large to give each member
a gain strictly greater than $\delta$. This proves the assertion
under the Aumann-strict criterion and hence under the other two
criteria as well.

Finally, for every $\kappa>s_-$ there exists
$s\in(s_-,s_+)\cap(0,\kappa]$. By atomlessness, we can choose a
coalition of this mass. Thus the radius is $s_-$, even if
$s_+\leq1$ and no coalition of mass $s\geq s_+$ can block.
In particular, when the radius lies strictly between zero and one,
it is proportional to $1/r$. For a fixed change in each member's
state, the change in the target depends on $r$ and $s$ only through
their product.

\smallskip
\noindent\emph{\trackingcase{different}.}
Here $r\ne1$ and $m^*\not\equiv0$. Fix a coalition $S$ of mass
$s>0$ and an open interval $J\subset(0,T)$ on which $m^*$ is not
identically zero. We choose a displacement supported in $J$ for
which the linear term in \eqref{eq:impact-at-mean} is negative.
To this end, let $\varphi\in C_c^\infty(J)$ be nonnegative and
strictly positive in a neighborhood of a time $t$ at which
$m_t^*\ne0$. Set
\[
 z_t=-\operatorname{sgn}(r-1)\,\varphi(t)m_t^*.
\]
Then $z\in\mathcal H$. Since $C_t\succ0$ and $m^*$ is continuous,
\[
 (r-1)\mathfrak b(m^*,z)
 =-|r-1|\int_J\varphi(t)(m_t^*)^{\mathsf T}C_tm_t^*\,\dd t<0.
\]

As in \trackingcase{equal}, let each member add $\varepsilon u^z$
to her equilibrium control. Since $z$ has compact support in $J$,
both $z$ and its weak derivative vanish a.e.\ outside $J$, and so
does $u^z$. Each member's state changes by $\varepsilon z$, while
the states of all players outside $S$ remain unchanged. Consequently,
the new population mean is
\[
 m_t^{\mathrm{dev}}=m_t^*+s\varepsilon z_t.
\]
In particular, each member's state and the population mean return
to their equilibrium paths before the end of $J$. Evaluating
$F_s(s\varepsilon z)$ as above, we obtain for each $i\in S$,
\begin{equation}
 \begin{aligned}
 \Delta^i(\varepsilon)
 &=\gamma sr(r-1)\varepsilon\mathfrak b(m^*,z)+\frac{\varepsilon^2}{2}
 \left[\mathfrak a(z,z)
       -\gamma(2rs-r^2s^2)\mathfrak b(z,z)\right].
 \end{aligned}
 \label{eq:tracking-small-common-block}
\end{equation}

By our choice of $z$, the coefficient of $\varepsilon$ is strictly
negative for every $s>0$. Hence, for each fixed $s$, we may choose
$\varepsilon>0$ sufficiently small so that $\Delta^i(\varepsilon)<0$
for every member. Thus every coalition of positive mass can block
at zero tolerance, even if the deviation is confined to $J$. It
follows that the radius is zero in both the restricted and the
unrestricted problems.

For a fixed $\delta>0$, Proposition~\ref{prop:continuum-gain-by-mass}
gives $G(s)\to0$ as $s\downarrow0$. Hence there exists $\kappa>0$
such that $G(s)\leq\delta$ for all $s\in(0,\kappa]$. This proves
that the radius is strictly positive and completes the proof.
\end{proof}

\begin{remark}[Deviations confined to a time interval]
In \trackingcase{different}, the preceding proof applies to any
open interval $J\subset(0,T)$ on which $m^*$ is not identically
zero. In \trackingcase{equal}, restricting the control and state
changes to $J$ may increase the robustness radius. Indeed, in
\eqref{eq:first-eigenvalue} we must then minimize the Rayleigh
quotient over displacements that vanish outside $J$. This
restriction can increase the minimum if no eigenfunction
corresponding to $\Lambda_0$ vanishes outside $J$.
\end{remark}

\subsection{Gain tolerances and profitable displacements}
\label{subsec:proof-coalition-impact}

We first derive the expansion of the radius for small tolerances
and study its continuity as a function of the tolerance. We then
estimate the largest displacement that a coalition can induce
while improving its members' costs.

\begin{proof}[Proof of Theorem~\ref{thm:continuum-tolerance-radius}]
By Theorem~\ref{thm:lq-radius}, a coalition of mass $s$ can block
if and only if $G(s)>\delta$. Since the radius is determined by
the infimum of all such masses, it suffices to study $G$ in a
neighborhood of zero for small $\delta>0$. We show that $G$ is
continuous and strictly increasing in this neighborhood and then
use its expansion at zero.

Choose $0<\sigma<\min\{1,1/r\}$ such that $\lambda_\sigma<\Lambda_0$.
Since $\lambda_s=\gamma(2rs-r^2s^2)$ is increasing on $[0,\sigma]$,
the form $\mathfrak q_s:=\mathfrak a-\lambda_s\mathfrak b$ is
coercive throughout this interval by
Corollary~\ref{cor:coercivity-threshold}. Fix $0<s\leq\sigma$ and
$0\ne z\in\mathcal H$. By \eqref{eq:impact-at-mean}, the cost
change $F_s(az)$ is a quadratic in $a$ with positive leading
coefficient $\mathfrak q_s(z,z)/(2s^2)$ and linear coefficient
$c_r\mathfrak b(m^*,z)$. Completing the square yields
\begin{equation}
 \sup_{a\in\R}[-F_s(az)]
 =\frac{s^2 c_r^2\mathfrak b(m^*,z)^2}{2\mathfrak q_s(z,z)}.
 \label{eq:gain-along-direction}
\end{equation}
Taking the supremum over all such directions $z$ gives
\begin{equation}
 G(s)=s^2H_*(s),\qquad
 H_*(s):=\frac{c_r^2}{2}\sup_{0\ne z\in\mathcal H}
          \frac{\mathfrak b(m^*,z)^2}{\mathfrak q_s(z,z)}.
 \label{eq:continuum-tolerance-gain-profile}
\end{equation}
For each nonzero $z$, the denominator $\mathfrak q_s(z,z)$
decreases with $s$. Hence $H_*$ is nondecreasing and
$H_*(s)\geq H_*(0)=G_*>0$. It follows that $G(s)=s^2H_*(s)$
is strictly increasing on $[0,\sigma]$, where we set $G(0)=0$.

To establish continuity, observe that the denominators in
\eqref{eq:continuum-gain-by-mass} satisfy
\[
 1-\frac{\lambda_s}{\Lambda_n}
 \geq 1-\frac{\lambda_\sigma}{\Lambda_0}>0
 \qquad (0\leq s\leq\sigma).
\]
Since $\sum_n b_n^2<\infty$, the series converges uniformly on
$[0,\sigma]$. In particular, $G$ is continuous on this interval.

Fix $0<\delta<G(\sigma)$. There exists a unique $s_\delta\in(0,\sigma)$
such that $G(s_\delta)=\delta$. No coalition of mass at most
$s_\delta$ can block, since the gain must be strictly greater than
$\delta$. On the other hand, every coalition of mass in
$(s_\delta,\sigma]$ can block. Hence the radius equals $s_\delta$,
irrespective of the behavior of $G$ on $(\sigma,1]$.

Finally, $s_\delta\to0$ as $\delta\downarrow0$. Substituting
$s=s_\delta$ in \eqref{eq:continuum-small-coalition-gain} gives
\[
 \delta=G_*s_\delta^2+O(s_\delta^3).
\]
Since $G_*>0$, we first obtain $s_\delta=O(\sqrt{\delta})$.
Taking square roots then gives
$\sqrt{\delta/G_*}=s_\delta+O(s_\delta^2)
=s_\delta+O(\delta)$, as claimed.
\end{proof}

\begin{proof}[Proof of Proposition~\ref{prop:continuum-radius-continuity}]
The set of masses for which a coalition can block decreases as
the tolerance increases. Hence $\delta\mapsto R^\delta$ is
nondecreasing and has at most countably many discontinuities.
To prove right continuity, we may assume that $R^\delta<1$.
Fix $\kappa\in(R^\delta,1]$. By Theorem~\ref{thm:lq-radius},
there exists $s\in(0,\kappa]$ such that $G(s)>\delta$. Thus,
$G(s)>\delta+\epsilon$ for all sufficiently small $\epsilon>0$.
It follows that $R^\delta\leq R^{\delta+\epsilon}\leq\kappa$.
Letting first $\epsilon\downarrow0$ and then
$\kappa\downarrow R^\delta$ gives right continuity.

In \trackingcase{none} and \trackingcase{equal}, the radius is
constant by Theorem~\ref{thm:lq-radius}. We therefore turn to
\trackingcase{different} and prove left continuity at $\delta>0$
under each of the two stated conditions. Fix $0<s<t<R^\delta$.
It suffices to show that $\sup_{0<u\leq s}G(u)<\delta$. Indeed,
this would imply that $R^{\delta-\epsilon}\geq s$ for all
sufficiently small $\epsilon>0$, and $s$ can be chosen arbitrarily
close to $R^\delta$.

Suppose first that $0<r<1$. Taking $M=s^2z$ in
\eqref{eq:impact-at-mean}, we obtain
\[
 \frac{G(s)}{s^2}
 =\sup_{z\in\mathcal H}\left\{
 -\tfrac12\mathfrak a(z,z)+\tfrac{\lambda_s}{2}\mathfrak b(z,z)
 -c_r\mathfrak b(m^*,z)\right\}.
\]
Since $\lambda_s=\gamma(2rs-r^2s^2)$ is increasing on $[0,1]$,
$s\mapsto G(s)/s^2$ is nondecreasing on $(0,1]$. Thus, for every
$0<u\leq s$, we have
$G(u)\leq(s/t)^2G(t)\leq(s/t)^2\delta<\delta$.

Suppose next that $r>1$ and $\theta_r<\Lambda_0$. Then
$\lambda_s\leq\gamma<\theta_r<\Lambda_0$ for all $s\in[0,1]$.
Each factor multiplying $b_n^2/2$ in
\eqref{eq:continuum-gain-by-mass} is strictly increasing on
$(0,1]$. Indeed,
\[
 \frac{\dd}{\dd s}\frac{s^2}{1-\lambda_s/\Lambda_n}
 =\frac{2s(1-\theta_r s/\Lambda_n)}
        {(1-\lambda_s/\Lambda_n)^2}>0.
\]
Since $G_*>0$ in \trackingcase{different}, at least one of the
$b_n$'s is nonzero. Hence $G$ is strictly increasing, and
$\sup_{0<u\leq s}G(u)=G(s)<G(t)\leq\delta$. This completes the
proof of left continuity.
\end{proof}

\begin{proof}[Proof of Theorem~\ref{thm:continuum-mean-impact}]
We first consider the two cases in which the linear term in
\eqref{eq:impact-at-mean} vanishes. In \trackingcase{different},
we fix the direction of the displacement and determine the range
of its magnitudes for which the coalition can block. Optimizing
over the directions then gives the desired estimate for small
coalitions.

\smallskip
\noindent\emph{Step 1. The cases of a vanishing linear term.}
If $r=0$, no coalition can block, and part~\textup{(i)} follows.
In \trackingcase{equal}, fix $s\in(0,1]$ and $t>0$. By
\eqref{eq:first-eigenvalue-normalized} and \eqref{eq:impact-at-mean},
the minimum of $F_s(M)$ over $\|M\|_C=t$ is
$t^2(\Lambda_0-\lambda_s)/(2s^2)$, attained along a lowest
eigenfunction. Hence, when $p_r(s)=\Lambda_0-\lambda_s<0$, a
coalition of mass $s$ can give each member a gain strictly greater
than $\delta$ with a displacement of size $t$ if and only if
$t>s\sqrt{2\delta/[-p_r(s)]}$. Equality gives a gain of $\delta$.
When $p_r(s)\geq0$, no displacement is profitable. Thus whenever
a coalition can block, it can do so with arbitrarily large
displacements, since the admissible controls have no common energy
bound. Part~\textup{(ii)} now follows from Theorem~\ref{thm:lq-radius}.

\smallskip
\noindent\emph{Step 2. The maximal displacement in \trackingcase{different}.}
For any fixed $\delta>0$, Theorem~\ref{thm:lq-radius} yields
$D^\delta(\kappa)=0$ for all sufficiently small $\kappa$.
We next give the exact formula for $d^\delta(s)$ at any fixed
$s\in(0,1]$. Recall that $\mathcal U=\{z\in\mathcal H:\|z\|_C=1\}$.
For $z\in\mathcal U$, put $A_s(z)=\mathfrak a(z,z)-\lambda_s$
and $L(z)=|c_r\mathfrak b(m^*,z)|$. If $\lambda_s<\Lambda_0$,
we claim that
\begin{equation}
 d^\delta(s)=s^2\!
 \sup_{\substack{z\in\mathcal U\\s^2L(z)^2>2\delta A_s(z)}}
 \frac{L(z)+\sqrt{L(z)^2-2\delta A_s(z)/s^2}}{A_s(z)} .
 \label{eq:impact-ray-delta}
\end{equation}
If $\lambda_s>\Lambda_0$, then $d^\delta(s)=+\infty$. In the
remaining case $\lambda_s=\Lambda_0$, we have $d^\delta(s)=+\infty$
if $G(s)>\delta$ and $d^\delta(s)=0$ otherwise.

In particular, at $\delta=0$ and $\lambda_s<\Lambda_0$,
\eqref{eq:impact-ray-delta} reduces to
\begin{equation}
 d(s)=2s^2|c_r|\sup_{z\in\mathcal U}
 \frac{|\mathfrak b(m^*,z)|}{\mathfrak a(z,z)-\lambda_s}.
 \label{eq:impact-ray}
\end{equation}
If $\lambda_s\geq\Lambda_0$, then $d(s)=+\infty$.

To prove these assertions, write $M=\pm tz$, where $t>0$ and
$z\in\mathcal U$. Choosing the sign that minimizes $F_s(M)$ gives
\[
 \frac{t^2}{2s^2}(\mathfrak a(z,z)-\lambda_s)
   -t|c_r|\,|\mathfrak b(m^*,z)|.
\]
Suppose first that $\lambda_s<\Lambda_0$. Then $A_s(z)>0$.
The preceding expression is strictly less than $-\delta$ for some
$t>0$ if and only if $s^2L(z)^2>2\delta A_s(z)$. In this case,
the admissible values of $t$ lie strictly between the two roots
of $A_s(z)t^2/(2s^2)-L(z)t+\delta=0$. Taking the supremum of the
larger root over all such $z$ yields \eqref{eq:impact-ray-delta}.
For $\delta=0$, directions with $L(z)=0$ contribute zero to the
supremum in \eqref{eq:impact-ray} and may be included.

If $\lambda_s>\Lambda_0$, choosing $z$ to be a normalized lowest
eigenfunction makes the quadratic coefficient negative. The gain
therefore exceeds $\delta$ for all sufficiently large $t$.

Finally, suppose that $\lambda_s=\Lambda_0$. If $G(s)\leq\delta$,
there is no block. Otherwise choose $M_0$ such that
$F_s(M_0)<-\delta$. At $\delta=0$, such an $M_0$ always exists
by Theorem~\ref{thm:lq-radius}. Let $e_0$ be a lowest eigenfunction
and choose its sign so that $c_r\mathfrak b(m^*,e_0)\leq0$.
Since $(\mathfrak a-\Lambda_0\mathfrak b)(e_0,z)=0$ for every
$z\in\mathcal H$, adding $t e_0$ to $M_0$ leaves the quadratic
term unchanged. Thus $F_s(M_0+t e_0)\leq F_s(M_0)<-\delta$ for
all $t>0$, while $\|M_0+t e_0\|_C\to\infty$.

\smallskip
\noindent\emph{Step 3. The expansion for small coalitions in \trackingcase{different}.}
Since $\lambda_s=O(s)$ as $s\downarrow0$ and
$\mathfrak a(z,z)\geq\Lambda_0$ on $\mathcal U$, we have
$(\mathfrak a(z,z)-\lambda_s)^{-1}
=(1+O(s))/\mathfrak a(z,z)$ uniformly over $z\in\mathcal U$.
By the Cauchy--Schwarz inequality, the supremum defining $K_*$
is finite. It is strictly positive by the choice of $z$ in the
proof of Theorem~\ref{thm:lq-radius} in \trackingcase{different},
after normalization. It follows from \eqref{eq:impact-ray} that
$d(s)=K_*s^2+O(s^3)$. Taking $s=\kappa$ for the lower bound on
$D(\kappa)$ and the supremum over $0<s\leq\kappa$ for the upper
bound yields \eqref{eq:impact-constant}.
\end{proof}

\begingroup
\footnotesize
\bibliographystyle{plain}
\bibliography{reference}
\endgroup

\end{document}